\documentclass[letterpaper,10pt]{article}
\usepackage[utf8]{inputenc}
\usepackage[T1]{fontenc}
\usepackage{lmodern}
\usepackage[margin=1in]{geometry} 
\usepackage{indentfirst}
\usepackage{amsmath,amssymb,mathtools}
\usepackage{mathrsfs}
\usepackage{microtype}
\usepackage{romannum}
\allowdisplaybreaks[2]
\usepackage{amsthm}
\usepackage{xcolor}
\usepackage[colorlinks=true,bookmarks=false,linkcolor=blue,citecolor=blue,urlcolor=blue]{hyperref}
\hypersetup{pdftitle={Blow-Up Behavior of Least-Energy Solutions to a Subcritical Problem Involving the Logarithmic Laplacian},pdfauthor={Qianqiao Guo, Yao Yao, Mei Yu}}
\newtheorem{theorem}{Theorem}[section]
\newtheorem{lemma}[theorem]{Lemma}
\newtheorem{proposition}[theorem]{Proposition}
\newtheorem{corollary}[theorem]{Corollary}
\newtheoremstyle{uprightremark}
{\topsep}                       % Space above
{\topsep}                       % Space below
{\normalfont}                   % Body font: same as normal text
  {0pt}                           % Indentation
  {\bfseries}                     % Heading font
  {.}                             % Punctuation after heading
  {5pt plus 1pt minus 1pt}        % Space after heading
  {}                              % Heading specification

\theoremstyle{uprightremark}
\newtheorem{remark}[theorem]{Remark}
\newtheorem*{unnumberedremark}{Remark}

\theoremstyle{plain}
\numberwithin{equation}{section}
\newif\ifReview \Reviewtrue

\begin{document}
\pagenumbering{arabic}
\title{\textbf{Blow-Up Behavior of Least-Energy Solutions to a Subcritical Problem Involving the Logarithmic Laplacian}}
\author{%
	\textbf{Qianqiao Guo,${}^{1}$ Yao Yao,${}^{2}$ and Mei Yu${}^{3}$}\\[2mm]
	{\footnotesize\itshape School of Mathematics and Statistics, Northwestern Polytechnical University, Xi'an 710129, China}\\
	{\footnotesize ${}^{1}$\texttt{gqianqiao@nwpu.edu.cn}\quad${}^{2}$\texttt{yaoyao1994@mail.nwpu.edu.cn}\quad${}^{3}$\texttt{yumei@nwpu.edu.cn}}%
}
\date{}
\maketitle
\begin{abstract}
In this paper, we study the blow-up behavior of nonnegative least-energy
solutions $u_q$ to a subcritical problem involving the logarithmic
Laplacian, that is, 
\[
\begin{cases}
\mathcal{L}_\Delta u=\dfrac{4q}{n}u\log u&\text{in }\Omega,\\[1mm]
u=0&\text{in }\mathbb R^n\setminus\Omega,
\end{cases}
\]
where $\Omega\subset\mathbb R^n$ $(n\geq2)$ is a bounded smooth domain, $q\in(0,1)$, $\mathcal{L}_\Delta$ is the logarithmic Laplacian. We prove that $\|u_q\|_{L^\infty(\Omega)}\rightarrow\infty$  as $q\to1^{-}$, and that for every sequence $q_j\to1^-$, there exists a subsequence, still denoted by $q_j$, such that $u^2_{q_j}dx$
concentrates at a minimizer~of $I_\Omega(x):=
\int_{\mathbb R^n\setminus\Omega}
\frac{dy}{|x-y|^{2n}},
\ x\in\Omega$.
We also determine the exact blow-up rate and the precise outer profile away from the concentration point.
\end{abstract}
\medskip

\section{Introduction}
Fractional diffusion models arise in population dynamics, where the
fractional order describes different dispersal strategies, including
long-distance movements \cite{PellacciVerzini}. The relevance of small
fractional orders in such models motivates the study of small-order
asymptotics for fractional problems \cite{CV}. In this analysis, the logarithmic Laplacian arises naturally in the first-order
expansion of the fractional Laplacian at $s=0$ \cite{ChenWeth}.

For \(s\in(0,1)\), the
fractional Laplacian is defined by
\[
(-\Delta)^s u(x)
=C_{n,s}\,\mathrm{P.V.}\!\int_{\mathbb{R}^n}
\frac{u(x)-u(y)}{|x-y|^{n+2s}}\,\mathrm{d}y,
\qquad
C_{n,s}
=\frac{4^s\Gamma\!\left(\frac n2+s\right)}
{\pi^{n/2}|\Gamma(-s)|},
\]
where P.V. stands for the Cauchy principal 
value. For \(u\in C_c^2(\mathbb{R}^n)\), Chen and Weth \cite{ChenWeth} established
the pointwise expansion
\[
(-\Delta)^s u(x)
=u(x)+s\mathcal{L}_\Delta u(x)+o(s)
\qquad\text{as }s\to0^{+},
\]
where $\mathcal{L}_\Delta u(x)
:=\left.\frac{\mathrm d}{\mathrm ds}\right|_{s=0}
\bigl[(-\Delta)^s u\bigr](x)$ is the 
logarithmic Laplacian. They also proved that,  for \(u\in C_c^\beta(\mathbb{R}^n)\) with some $\beta>0$, the logarithmic Laplacian admits
the integral representation
\begin{equation*}%\label{eq:loglap-pointwise-normalization}
\mathcal{L}_\Delta u(x)
:=
c_n\int_{\mathbb{R}^n}
\frac{u(x)\mathbf{1}_{B_1(x)}(y)-u(y)}
{|x-y|^n}\,\mathrm{d}y
+\rho_n u(x),
\end{equation*}
where
\[
c_n:=\pi^{-n/2}\Gamma\!\left(\frac n2\right)
=\frac{2}{|\mathbb{S}^{n-1}|},
\qquad
\rho_n:=2\log 2+\psi\!\left(\frac n2\right)-\gamma_{\mathrm E}.
\]
Here, \(\psi:=\Gamma'/\Gamma\), \(\gamma_{\mathrm E}:=-\Gamma'(1)\).

%The logarithmic Laplacian also appears in the small-order limit
%of nonlinear fractional Dirichlet problems \cite{CV}.
We assume here and hereafter that $\Omega\subset\mathbb R^n$, $n\ge2$, is a bounded smooth domain.
% Consider 
%the fractional Dirichlet problem
%\[
%\begin{cases}
%(-\Delta)^s u_s=|u_s|^{p_s-2}u_s
%&\text{in }\Omega,\\
%u_s=0
%&\text{in }\mathbb R^n\setminus\Omega
%\end{cases}
%\]
%has the critical Sobolev exponent
%\[
%2_s^*=\frac{2n}{n-2s}=2+\frac4n s+o(s).
%\]
%For $p_s=2+\mu s+o(s)$ with $0<\mu<4/n$, we have
%$2<p_s<2_s^*$ for all sufficiently small $s>0$.
%Expanding both the operator and the nonlinearity to first
%order at $s=0$ formally yields 
Hern\'andez-Santamar\'ia et al. \cite{CV} considered the Dirichlet
problem involving the logarithmic
Laplacian
\begin{equation}\label{eq:main-problem}
	\begin{cases}
		\mathcal{L}_\Delta u=\dfrac{4q}{n}u\log |u|
		&\text{in }\Omega,\\
		u=0
		&\text{in }\mathbb R^n\setminus\Omega,
	\end{cases}
\end{equation}
and proved the existence of least-energy solutions $u_q$ for the subcritical case, that is, as $q\in (0,1)$. They also showed that all least-energy solutions have
constant sign. So a nonnegative solution $u_q$ may be chosen. 
%The endpoint $q=1$ corresponds to the critical coefficient $4/n$in the sharp logarithmic Sobolev inequality\cite[Proposition~3.8]{CV}.The strict inequality $4q/n<4/n$ is essential to the compactnessargument used in \cite{CV} to establish existence.
At the endpoint $q=1$, the critical equation \[
\mathcal{L}_\Delta u=\frac4n u\log u
\qquad\text{in }\mathbb R^n
\]
admits the explicit family of positive solutions
\begin{equation}\label{eq:whole-space-bubble}
U_{\widetilde x,\varepsilon}(x)
=
\beta_n
\left(
\frac{\varepsilon}
{\varepsilon^2+|x-\widetilde x|^2}
\right)^{n/2},
\qquad
\widetilde x\in\mathbb R^n,\quad \varepsilon>0,
\end{equation}
where
$\beta_n=2^{n/2}\exp\!\left(\frac n2\psi\!\left(\frac n2\right)\right)
$. These solutions have the same norm in $L^2(\mathbb R^n)$, see \cite[Theorem~1.1]{CZ}.

In this paper, we investigate the asymptotic behavior of nonnegative
least-energy solutions of \eqref{eq:main-problem} as $q\to1^-$.

For the semilinear elliptic Dirichlet problem
\[
\begin{cases}
-\Delta u=n(n-2)u^{p-1}
&\text{in }\Omega,\\
u=0 &\text{on }\partial\Omega,
\end{cases}
\]
where $\Omega\subset\mathbb R^n$ ($n\ge3$) is
a bounded smooth domain and
$p\in(2,2^*)$, with $2^*:=2n/(n-2)$
being the critical Sobolev exponent,
the blow-up behavior of least-energy positive
solutions as $p\to(2^*)^-$ has been extensively
studied; see \cite{BrezisPeletier1989,FlucherWei1997,GrossiSaldanaTavares2020,
Han1991,LiWeiZou2023,Palatucci2011,Rey1989,Rey1990}
and the references therein.
See also \cite{DouZhu2019,Guo2019} for the related nonlocal integral equations associated 
with Hardy--Littlewood--Sobolev inequalities.
%In particular, Guo \cite{} studiedthe blow-up behavior of extremal-energypositive solutions to integral equationswith Riesz kernels on bounded domains.

To state our main results, let
\begin{equation*}%\label{eq:beta-Astar-normalization}
A_*:=\int_{\mathbb R^n}U_{0,1}^2\,dx
=\beta_n^2\pi^{n/2}\frac{\Gamma(n/2)}{\Gamma(n)},
\end{equation*}
which is the common squared $L^2$ norm of the bubbles
in \eqref{eq:whole-space-bubble}.
We also introduce the geometric potential
\[
I_\Omega(x):=
\int_{\mathbb R^n\setminus\Omega}
\frac{dy}{|x-y|^{2n}},
\qquad x\in\Omega,
\]
and write
\[
I_*:=\min_{x\in\Omega}I_\Omega(x),
\qquad
\mathcal A_\Omega:=
\{x\in\Omega\ | \ I_\Omega(x)=I_*\}.
\]
The energy space $\mathbb H(\Omega)$ and the notion of weak solution
for \eqref{eq:main-problem} are defined in
Section~\ref{sec:variational-preliminaries}.

%The first result concerns the regularity of the weak solution to \eqref{eq:main-problem}.
\begin{theorem}\label{thm:boundary-continuity}
Fix $q\in(0,1)$. If $u_q\in\mathbb{H}(\Omega)$ is a nonnegative weak
solution to \eqref{eq:main-problem}, then $u_q\in C(\overline{\Omega})\cap\mathcal{L}^{\gamma}_{\mathrm{loc}}(\Omega)$ for some $\gamma>1$ depending only on $n$. Moreover, $u_q=0$ on
$\partial\Omega$ and the equation holds pointwise in $\Omega$.
If $u_q\not\equiv0$, then $u_q>0$ in $\Omega$.
\end{theorem}

\begin{unnumberedremark}
Following \cite{MA}, set
$\ell(r):=|\log(\min\{r,1/10\})|^{-1}$ for $r>0$.
For $\alpha>0$, a function $v$ belongs to the local log-H\"older
space $\mathcal{L}^{\alpha}_{\mathrm{loc}}(\Omega)$ if, for every
ball $B\subset\Omega$,
\[
[v]_{\mathcal{L}^{\alpha}(B)}
:=
\sup_{\substack{x,y\in B\\x\ne y}}
\frac{|v(x)-v(y)|}{\ell(|x-y|)^{\alpha}}
<\infty.
\]
When $\alpha>1$, the modulus $\ell^\alpha$ satisfies the Dini
condition
\[
\int_0^{1/10}\ell(r)^\alpha\,\frac{dr}{r}<\infty.
\]
In particular, $u_q$ is locally Dini continuous in $\Omega$.
\end{unnumberedremark}
%\begin{unnumberedremark}
%It is easy to see that every nontrivial nonnegative solution $u_q$ is strictly positive
%in $\Omega$. 
%\end{unnumberedremark}
\begin{theorem}\label{thm:main-introduction}
Let $u_q$ be a nonnegative least-energy
solution to \eqref{eq:main-problem} for $q\in(0,1)$.
Choose any maximum point $x_q\in\Omega$ and set
\[
M_q:=u_q(x_q)=\max\limits_{x\in\overline{\Omega}}u_q(x),
\qquad
\mu_q:=M_q^{-2q/n}.
\]
Then as $q\to1^-$,

(\Romannum{1}).
$M_q\to\infty$, and
\[
\frac{u_q(x_q+\mu_q z)}{M_q}
\to
V_*(z):=
\left(1+\frac{|z|^2}{\beta_n^{4/n}}\right)^{-n/2}
\]
locally uniformly in $\mathbb R^n$ and strongly in
$L^2(\mathbb R^n)$;

(\Romannum{2}). $
\operatorname{dist}(x_q,\mathcal A_\Omega)\to 0.$ Moreover,
\[M_q
\sim
\left(
\frac{\beta_n^4 I_*}{A_*}
\frac{|\log(1-q)|}{1-q}
\right)^{1/2};
\]

(\Romannum{3}).
for any $q_j\to1^-$ such that
$x_{q_j}\to x_*\in\mathcal A_\Omega$, one has
\[
u_{q_j}^2\,dx
\rightharpoonup A_*\delta_{x_*}
\]
as finite measures on $\overline\Omega$, and
\[
M_{q_j}u_{q_j}
\to
\frac{\beta_n^2}{|\,\cdot-x_*\,|^n}
\qquad
\text{in }C_{\mathrm{loc}}
\bigl(\Omega\setminus\{x_*\}\bigr).
\]
%If $\mathcal A_\Omega=\{x_*\}$, then $x_q\to x_*$ and these conclusions hold for the whole family.

\end{theorem}

The paper is organized as follows.
Section~\ref{sec:regularity} introduces the variational framework and proves
Theorem~\ref{thm:boundary-continuity}. Sections~\ref{sec:single-bubble},
\ref{sec:precise-upper-bound}, and~\ref{sec:mass-outer-profile} prove
parts (I), (II), and (III) of Theorem~\ref{thm:main-introduction}, respectively.
%Appendix~\ref{app:euclidean-stability} deduces the Euclidean form of the quantitative stability estimate used in the blow-up analysis, with the normalization adopted in this paper.

\section{Variational framework and regularity}
\label{sec:regularity}

\subsection{Variational framework}
\label{sec:variational-preliminaries}

The corresponding variational
framework is from \cite{ChenWeth, CV}. The space associated with \eqref{eq:main-problem} is
\[
\mathbb{H}(\Omega):=
\left\{
u\in L^2(\mathbb{R}^n):\iint_{\substack{x,y\in\mathbb{R}^n\\ |x-y|\le 1}}
\frac{|u(x)-u(y)|^2}{|x-y|^n}\,dxdy<\infty\quad \text{and}\:u=0 \ \text{in}\ \mathbb{R}^n\setminus\Omega
\right\},
\]
which is equipped with the inner product
\[
\mathcal{E}(u,v)
:=
\frac{c_n}{2}
\iint_{\substack{x,y\in\mathbb{R}^n\\ |x-y|\le 1}}
\frac{(u(x)-u(y))(v(x)-v(y))}{|x-y|^n}\,dxdy.
\]
The associated norm is given by
\[
\|u\|_{\mathbb{H}(\Omega)}
:=
\left(
\frac{c_n}{2}
\iint_{\substack{x,y\in\mathbb{R}^n\\ |x-y|\le 1}}
\frac{|u(x)-u(y)|^2}{|x-y|^n}\,dx\,dy
\right)^{1/2}.
\]
For bounded smooth domains this is a Hilbert space, and the embedding
$\mathbb H(\Omega)\hookrightarrow L^2(\Omega)$ is compact; see
\cite{CorreaDePablo}. 
The logarithmic Laplacian $\mathcal{L}_\Delta$ is associated with the bilinear form
\[
\begin{aligned}
\mathcal{E}_L(u,v)= \mathcal{E}(u,v)
-c_n\iint_{\substack{x,y\in\mathbb{R}^n\\ |x-y|\ge 1}}
\frac{u(x)v(y)}{|x-y|^n}\,dx\,dy
+\rho_n\int_{\mathbb{R}^n}u(x)v(x)\,dx.
\end{aligned}
\]
%and then
%\[
%\mathcal{E}_L(u,u)
%=
%\mathcal{E}(u,u)
%-c_n
%\iint_{\substack{x,y\in\mathbb{R}^n\\ |x-y|\ge 1}}
%\frac{u(x)u(y)}{|x-y|^n}\,dx\,dy
%+\rho_n\int_{\mathbb{R}^n}u(x)^2\,dx.
%\]
For fixed $q\in(0,1]$, we say that a nonnegative function
$u\in\mathbb{H}(\Omega)$ is a weak solution of \eqref{eq:main-problem} if
\begin{equation}\label{eq:weak-sol}
\mathcal{E}_L(u,v)=\frac{4q}{n}\int_{\Omega}u v\log u\,dx
\qquad \text{for all } v\in\mathbb{H}(\Omega).
\end{equation}

%We write $u_q$ when referring to a family of such solutions.
Set
\[
A(u):=\int_{\mathbb R^n}u^2\,dx,\qquad
S(u):=\int_{\mathbb R^n}u^2\log u^2\,dx,\qquad
\mathcal Q(u):=\mathcal{E}_L(u,u).
\]
%For $u\in\mathbb H(\Omega)$ we always use its zero extension, so the integrals defining $A$ and $S$ agree with those over $\Omega$. 
The energy functional associated with
\eqref{eq:main-problem} is
\[
J_q(u):=\frac12\mathcal Q(u)-\frac{q}{n}S(u)+\frac{q}{n}A(u).
\]
Set
$D_q(u):=\mathcal Q(u)-\frac{2q}{n}S(u)$.
The Nehari manifold is defined by
\[
\mathcal{N}_q
:=
\{u\in\mathbb H(\Omega)\setminus\{0\}:D_q(u)=0\}.
\]
Testing \eqref{eq:weak-sol} with $v=u$ gives
\[
\mathcal Q(u)=\frac{4q}{n}\int_\Omega u^2\log u\,dx
=\frac{2q}{n}S(u).
\]
Thus every nontrivial weak solution belongs to $\mathcal N_q$, and
$J_q(u)=\frac{qA(u)}{n}$ on $\mathcal N_q$. A solution $u_q\in \mathcal{N}_q$ is called a least-energy solution of \eqref{eq:main-problem} if
\[
J_q(u_q)=\inf_{v\in \mathcal{N}_q}J_q(v).
\]

\subsection{Regularity of weak solutions}
\begin{proposition}
\label{prop:subcritical-boundedness}
Let $q\in(0,1)$. Then every nonnegative weak solution
$u_q\in\mathbb H(\Omega)$ to \eqref{eq:main-problem} belongs to
$L^\infty(\Omega)$.
\end{proposition}
\begin{proof}
We first choose a test function for \eqref{eq:weak-sol}. Define 
\[
\Psi_{p,M}(t):=\begin{cases}
t^{p-1}	& \text{if}\ \  0\le t<M,\\
tM^{p-2}	&\text{if}\ \ t\ge M,
\end{cases}
\]
where $p>2, M\ge1$. Then it is easy to check that $\Psi_{p,M}(u_q)\in\mathbb H(\Omega)$. For simplicity, we omit the subscript $q$ here. 
Set
\[\begin{aligned}
	\mathcal I_1&:=\frac{c_n}{2}
	\iint_{\substack{x,y\in\mathbb{R}^n\\ |x-y|\le 1}}
	\frac{(u(x)-u(y))(\Psi_{p,M}(u)(x)-\Psi_{p,M}(u)(y))}{|x-y|^n}\,dxdy;\\
	\mathcal I_2&:=
	-c_n\iint_{\substack{x,y\in\mathbb{R}^n\\ |x-y|\ge 1}}
	\frac{u(x)\Psi_{p,M}(u)(y)}{|x-y|^n}\,dx\,dy;\\
	\mathcal I_3&:=\int_{\Omega}u(x)\Psi_{p,M}(u)(x)\,dx;\\
	\mathcal I_4&:=\int_{\Omega}u(x) \Psi_{p,M}(u)(x)\log u(x) \,dx.
\end{aligned}
\]
Then by \eqref{eq:weak-sol},
\begin{equation}\label{eq:weak-sol-test}
\mathcal I_1+\mathcal I_2+\rho _n \mathcal I_3=\frac{4q}{n}\mathcal I_4.
\end{equation}

{\bf Claim.} It holds $\int_\Omega u^p\,dx\le C_1e^{C_2(p-2)},$
where $C_1,C_2>0$. 

Then for every $K>e^{C_2}$, 
\[
|\{u>K\}|
\le K^{-p}\int_\Omega u^p\,dx
\le C_1 e^{-2C_2}\left(\frac{e^{C_2}}{K}\right)^p
\to 0\qquad\text{as }p\to\infty.
\]
Thus $\|u\|_\infty<\infty$.

Now we prove the claim holds. For that, we use 
$\mathcal I_3, \mathcal I_4$ to estimate $\mathcal I_1, \mathcal I_2$.

For the first term $\mathcal I_1$, choose $\eta\in(0,1)$. If $0\le s\le\eta t$ and $t>0$, then
monotonicity of $\Psi_{p,M}(r)/r=\min\{r,M\}^{p-2}$ gives
\[
\Psi_{p,M}(s)\le\frac{s}{t}\Psi_{p,M}(t)
\le\eta\Psi_{p,M}(t).
\]
Together with $t-s\ge(1-\eta)t$, this implies
\[
(t-s)(\Psi_{p,M}(t)-\Psi_{p,M}(s))
\ge(1-\eta)^2 t\Psi_{p,M}(t).
\]
Define
\[
\begin{aligned}
\mathscr D_\eta
&:=\bigl\{(x,y)\in\mathbb R^n\times\mathbb R^n:
|x-y|<1,\ u(x)>0,\
u(y)\le\eta u(x)\bigr\},\\
\mathscr D_\eta^\top
&:=\bigl\{(x,y)\in\mathbb R^n\times\mathbb R^n:
(y,x)\in\mathscr D_\eta\bigr\}.
\end{aligned}
\]
Since $\eta<1$, $\mathscr D_\eta
\cap\mathscr D_\eta^\top
=\emptyset$.
Hence,
\[
\begin{aligned}
\mathcal I_1
&\ge \frac{c_n}{2}
\iint_{\mathscr D_\eta\cup\mathscr D_\eta^\top}
\frac{
(u(x)-u(y))
(\Psi_{p,M}(u)(x)-\Psi_{p,M}(u)(y))
}{|x-y|^n}\,dxdy\\
&=c_n\iint_{\mathscr D_\eta}
\frac{
(u(x)-u(y))
(\Psi_{p,M}(u)(x)-\Psi_{p,M}(u)(y))
}{|x-y|^n}\,dxdy\\
&\ge c_n(1-\eta)^2
\int_{\{u>0\}}u(x)\Psi_{p,M}(u)(x)
\left(
\int_{\substack{|x-y|<1\\
u(y)\le\eta u(x)}}
\frac{dy}{|x-y|^n}
\right)dx.
\end{aligned}
\]
For fixed $x$ with $u(x)>0$, let
\[
E_x:=\{y\in B_1(x):u(y)>\eta u(x)\}.
\]
Then
\[
|E_x|
\le\frac{1}{\eta^2u(x)^2}
\int_{E_x}u(y)^2\,dy
\le\frac{A(u)}{\eta^2u(x)^2}.
\]
If $A(u)/(\eta^2u(x)^2)<|B_1|$,
define $r_x\in(0,1)$ by
\[
|B_1|r_x^n=\frac{A(u)}{\eta^2u(x)^2}.
\]
Since $|x-y|^{-n}$ is radially decreasing,
the rearrangement inequality gives
\[
\begin{aligned}
\int_{B_1(x)\setminus E_x}
\frac{dy}{|x-y|^n}
&\ge
\int_{B_1(x)\setminus B_{r_x}(x)}
\frac{dy}{|x-y|^n}\\
&=|\mathbb S^{n-1}|\log\frac1{r_x}\\
&=\frac{|\mathbb S^{n-1}|}{n}
\left(
2\log u(x)
+\log\frac{|B_1|\eta^2}{A(u)}
\right).
\end{aligned}
\]
If $A(u)/(\eta^2u(x)^2)\ge|B_1|$,
the last expression is nonpositive,
so the same lower bound follows from
nonnegativity of the integral.
Using
$c_n|\mathbb S^{n-1}|=2$, we obtain
\begin{equation}\label{eq:boundedness-I1}
\mathcal I_1
\ge\frac{4(1-\eta)^2}{n}\mathcal I_4
+\frac{2(1-\eta)^2}{n}
\log\frac{|B_1|\eta^2}{A(u)}\mathcal I_3.
\end{equation}

For the second term $\mathcal I_2$, the monotonicity of $\Psi_{p,M}$ implies
\[
a\Psi_{p,M}(b)+b\Psi_{p,M}(a)
\le a\Psi_{p,M}(a)+b\Psi_{p,M}(b)
\quad(a,b\ge0).
\]
Since $u$ and $\Psi_{p,M}(u)$ vanish outside $\Omega$, we have
\[
\begin{aligned}
\iint_{|x-y|\ge1}
\frac{u(x)\Psi_{p,M}(u)(y)}{|x-y|^n}dxdy
&\le\frac12\iint_{\substack{x,y\in\Omega\\|x-y|\ge1}}
\frac{u(x)\Psi_{p,M}(u)(x)+u(y)\Psi_{p,M}(u)(y)}{|x-y|^n}\,dxdy\\
&=\int_\Omega u(x)\Psi_{p,M}(u)(x)
\left(\int_{\substack{y\in\Omega\\|x-y|\ge1}}
\frac{dy}{|x-y|^n}\right)dx.
\end{aligned}
\]
Consequently,
\begin{equation}
\label{eq:boundedness-far}
0\le -\frac{\mathcal I_2}{c_n}
=\iint_{|x-y|\ge1}
\frac{u(x)\Psi_{p,M}(u)(y)}{|x-y|^n}\,dxdy
\le |\Omega|\mathcal I_3.
\end{equation}

Combining \eqref{eq:boundedness-I1}, \eqref{eq:boundedness-far} with
\eqref{eq:weak-sol-test}, we obtain

\[
\frac{4q}{n}\mathcal I_4
\ge\frac{4(1-\eta)^2}{n}\mathcal I_4
+\left(\frac{2(1-\eta)^2}{n}\log\frac{|B_1|\eta^2}{A(u)}
-c_n|\Omega|+\rho_n\right)\mathcal I_3.
\]
%All coefficients in the parentheses are independent of $p$ and $M$.
Since $0<q<1$, we can choose $\eta\in(0,1-\sqrt q)$ small enough such that $(1-\eta)^2>q$ and
\begin{equation}
\label{eq:I-upperbound}
\mathcal I_4\le C_q\mathcal I_3,
\end{equation}
where $C_q=C(n,\Omega,q,A(u))\ge0$.

To continue we use the probability measure
$d\nu:=u^2dx/A(u)$ and set $F_{p,M}:=\min\{u,M\}^{p-2}$. Then 
\[\mathcal I_4\ge\int_\Omega u\,\Psi_{p,M}(u)\log \min\{u,M\}\,dx=\frac{A(u)}{p-2}\int F_{p,M}\log F_{p,M}\,d\nu.
\]
Jensen's inequality
for the convex function $s\mapsto s\log s$ gives
\[
\int F_{p,M}\log F_{p,M}\,d\nu
\ge\left(\int F_{p,M}\,d\nu\right)
\log\left(\int F_{p,M}\,d\nu\right)
=\frac{\mathcal I_3}{A(u)}\log\frac{\mathcal I_3}{A(u)}.
\]
%Since $\min\{u,M\}\le u$, we also have
%\[\int F_{p,M}\log F_{p,M}\,d\nu=\frac{p-2}{A(u)}\int_\Omega u\,\Psi_{p,M}(u)\log \min\{u,M\}\,dx\le\frac{p-2}{A(u)}\mathcal I_4.\]
Combining these two inequalities with \eqref{eq:I-upperbound} and using
$\mathcal I_3>0$, we obtain
\[
\log\frac{\mathcal I_3}{A(u)}\le C_q(p-2),
\qquad
\mathcal I_3\le A(u)e^{C_q(p-2)}.
\]

Let $M\to\infty$, we have
\[
\int_\Omega u^p\,dx\le A(u)e^{C_q(p-2)},
\qquad
\|u\|_p\le A(u)^{1/p}e^{C_q(p-2)/p}.
\]
Then the claim holds.
\end{proof}
% For $r>0$  set
% \[
% \ell(r):=\left|\log\bigl(\min\{r,0.1\}\bigr)\right|^{-1}.
% \]
% For $\alpha>0$, define\cite{MA}
% \[
% [u]_{\mathcal L^\alpha(\Omega)}
% :=
% \sup_{\substack{x,y\in \Omega\\x\neq y}}
% \frac{|u(x)-u(y)|}{\ell(|x-y|)^\alpha},
% \qquad
% \|u\|_{\mathcal L^\alpha(\Omega)}
% :=
% \|u\|_{L^\infty(\Omega)}+[u]_{\mathcal L^\alpha(\Omega)}.
% \]
% We denote by $\mathcal L^\alpha(\Omega)$ the space of functions
% for which this norm is finite, and write
% $u\in\mathcal L^\alpha_{\mathrm{loc}}(\Omega)$ if
% $u\in\mathcal L^\alpha(B)$ for every ball $B\subset \Omega$.
\begin{proof}[Proof of Theorem~\ref{thm:boundary-continuity}]
Fix $q\in(0,1)$ and let $u$ be a nonnegative weak solution of
\eqref{eq:main-problem}. W.l.o.g., let $u\not\equiv0$. Set $f:=\frac{4q}{n}u\log u$.
We use the zero extensions of $u$ and $f$ outside $\Omega$.
By Proposition~\ref{prop:subcritical-boundedness},
$u,f\in L^\infty(\mathbb R^n)$, and both have compact support.
Since $\Omega$ is smooth, it satisfies a uniform exterior sphere condition.
By \cite[Theorem~1.11]{ChenWeth}, $u\in C(\overline\Omega)$ and
$u=0$ on $\partial\Omega$.

Let $\eta_\varepsilon$ be a standard nonnegative symmetric
mollifier supported in $B_\varepsilon$, and define
\[
u_\varepsilon:=u*\eta_\varepsilon,
\qquad
f_\varepsilon:=f*\eta_\varepsilon
=\frac{4q}{n}(u\log u)*\eta_\varepsilon.
\]
Then $u_\varepsilon\in C_c^\infty(\mathbb R^n)$ and
\[
\|u_\varepsilon\|_\infty\le\|u\|_\infty,
\qquad
\|u_\varepsilon\|_2\le\|u\|_2,
\qquad
\|f_\varepsilon\|_\infty\le\|f\|_\infty.
\]
In particular, the singular integral defining
$\mathcal L_\Delta u_\varepsilon$ is absolutely convergent
at every point.

Set
$
\Omega_\varepsilon
:=\{x\in\Omega:
       \operatorname{dist}(x,\partial\Omega)>\varepsilon\}.
$
For $x\in\Omega_\varepsilon$, the function
$y\mapsto\eta_\varepsilon(x-y)$ belongs to
$C_c^\infty(\Omega)$ and is an admissible test function.
We have, for $x\in\Omega_\varepsilon$,
\begin{equation}\label{eq:mollified}
\mathcal L_\Delta u_\varepsilon(x)
=\mathcal E_L\bigl(u,\eta_\varepsilon(x-\cdot)\bigr)=\int_\Omega f(y)\eta_\varepsilon(x-y)\,dy
=f_\varepsilon(x).
\end{equation}
%Thus the mollified equation holds pointwise in $\Omega_\varepsilon$.

For smooth compactly supported function $v$, define
\[
\mathcal{L}_0v(x):=
\int_{B_1}\frac{v(x)-v(x+h)}{|h|^n}\,dh,
\qquad
j(h):=\mathbf1_{\{|h|\ge1\}}|h|^{-n}.
\]
Splitting the pointwise integral for
$\mathcal L_\Delta u_\varepsilon$ gives
\[
\mathcal{L}_0u_\varepsilon
=c_n^{-1}f_\varepsilon+j*u_\varepsilon
-c_n^{-1}\rho_nu_\varepsilon
=:F_\varepsilon
\qquad\text{in }\Omega_\varepsilon.
\]
%All operator evaluations in this equation are pointwise evaluations on the smooth function $u_\varepsilon$.
Since $j\in L^2(\mathbb R^n)$,
\[
\|j*u_\varepsilon\|_\infty
\le\|j\|_2\|u_\varepsilon\|_2
\le\|j\|_2\|u\|_2.
\]
Together with the $L^\infty$ bounds for $u_\varepsilon$
and $f_\varepsilon$, this gives
\[
\|F_\varepsilon\|_{L^\infty(\Omega_\varepsilon)}
\le C.
\]

It is easy to see that the operator $\mathcal{L}_0$ is translation invariant and uniformly elliptic.
To initiate the regularity iteration, we apply
\cite[Theorem~4.6]{MA} to the pointwise equation
$\mathcal L_0u_\varepsilon=F_\varepsilon$, noting that
$u_\varepsilon\in C_c^\infty(\mathbb R^n)$.
There exists an exponent $\gamma^{(0)}\in(0,1)$,
depending only on $n$, such that for any sufficiently
small $R>0$ with $B_{2R}(x_0)\subset\Omega$ and
all sufficiently small $\varepsilon$,
\[
\begin{aligned}
\|u_\varepsilon\|_{\mathcal L^{\gamma^{(0)}}(B_R(x_0))}
\le C_R\bigl(
&\|u_\varepsilon\|_{L^\infty(\mathbb R^n)}
+\|F_\varepsilon\|_{L^\infty(B_{2R}(x_0))}
\bigr)
\le C.
\end{aligned}
\]
Since $u_\varepsilon\to u$ in $L^2(\mathbb R^n)$, noting that, up to a subsequence, $u_\varepsilon\to u$ locally uniformly in $\Omega$, then
\[
u\in\mathcal L^{\gamma^{(0)}}_{\rm loc}(\Omega).
\]

We now establish a regularity improvement.
Fix $\vartheta\in(0,1)$.
The function $t\mapsto t\log t$, extended continuously at zero,
satisfies
\[
|s\log s-t\log t|
\le C_{\vartheta,\|u\|_\infty}|s-t|^\vartheta,
\qquad 0\le s,t\le\|u\|_\infty.
\]
Suppose that $u\in\mathcal L^\gamma(B_R(x_0))$, where
$B_R(x_0)\subset\Omega$ and $0<\gamma\le1$, and put
$\beta:=\vartheta\gamma\in(0,1)$.
For $x,y\in B_R(x_0)$,
\[
\begin{aligned}
|f(x)-f(y)|
&\le C|u(x)-u(y)|^\vartheta\\
&\le C[u]_{\mathcal L^\gamma(B_R(x_0))}^\vartheta
       \ell(|x-y|)^\beta.
\end{aligned}
\]
Thus $f\in\mathcal L^\beta(B_R(x_0))$.
Also $u\in\mathcal L^\beta(B_R(x_0))$, since $\beta<\gamma$.

For either $v=u$ or $v=f$, any $\varepsilon<R/2$, and $x,y\in B_{R/2}(x_0)$, we have
\[
\begin{aligned}
|(v*\eta_\varepsilon)(x)-(v*\eta_\varepsilon)(y)|
&\le\int\eta_\varepsilon(z)
       |v(x-z)-v(y-z)|\,dz\\
&\le[v]_{\mathcal L^\beta(B_R(x_0))}
       \ell(|x-y|)^\beta.
\end{aligned}
\]
Together with the $L^\infty$ bounds, this proves
\[
\|u_\varepsilon\|_{\mathcal L^\beta(B_{R/2}(x_0))}
+\|f_\varepsilon\|_{\mathcal L^\beta(B_{R/2}(x_0))}
\le C.
\]
%The supports of $u_\varepsilon$are contained in a fixed bounded set for sufficientlysmall $\varepsilon$. 
By \cite[Lemma~5.7]{MA}, for
$x,y\in B_{R/2}(x_0)$, we have
\[
\begin{aligned}
|(j*u_\varepsilon)(x)-(j*u_\varepsilon)(y)|
&\le C\|u_\varepsilon\|_\infty\ell(|x-y|)\\
&\le C\|u\|_\infty\ell(|x-y|)^\beta.
\end{aligned}
\]
Together with the preceding uniform bound, this gives
\[
\|j*u_\varepsilon\|_{\mathcal L^\beta(B_{R/2}(x_0))}
\le C.
\]
Combining the above estimates, we obtain
\[
\|F_\varepsilon\|_{\mathcal L^\beta(B_{R/2}(x_0))}
\le C.
\]
By \cite[Lemma~3.12 and Corollary~4.16]{MA},
there exists $\alpha_0\in(0,1)$, depending only on $n$,
such that for sufficiently small $R>0$,
\[
\begin{aligned}
\|u_\varepsilon\|_{\mathcal L^{\beta+\alpha_0}
                         (B_{R/140}(x_0))}
\le C_R\bigl(
&\|u_\varepsilon\|_{L^\infty(\mathbb R^n)}
+\|u_\varepsilon\|_{\mathcal L^\beta(B_{R/2}(x_0))}\\
&+\|F_\varepsilon\|_{\mathcal L^\beta(B_{R/2}(x_0))}
\bigr)
\le C.
\end{aligned}
\]
Passing to the limit as $\varepsilon\to0$, we obtain
\[
u\in\mathcal L^{\beta+\alpha_0}(B_{R/140}(x_0)).
\]
Therefore,
\begin{equation}
\label{eq:bootstrap-structure}
u\in\mathcal L^\gamma_{\rm loc}(\Omega)
\quad\to\quad
u\in\mathcal L^{\vartheta\gamma+\alpha_0}_{\rm loc}(\Omega),
\qquad 0<\gamma\le1.
\end{equation}

Choose $\vartheta\in(0,1)$ so that
$\alpha_0/(1-\vartheta)>1$, and set
\[
\gamma^{(k+1)}
:=\vartheta\gamma^{(k)}+\alpha_0.
\]
Then
\[
\gamma^{(k)}
=\vartheta^k\gamma^{(0)}
+\frac{\alpha_0(1-\vartheta^k)}{1-\vartheta}
\to\frac{\alpha_0}{1-\vartheta}>1.
\]
Let $k_*$ be the first index with $\gamma^{(k_*)}>1$.
Since $k_*<\infty$ and $0<\gamma^{(k)}\le1$ for $k<k_*$,
we may successively apply \eqref{eq:bootstrap-structure}.
Iterating \eqref{eq:bootstrap-structure}, we obtain
\[
u\in\mathcal L^{\gamma_*}_{\rm loc}(\Omega),
\qquad \gamma_*:=\gamma^{(k_*)}>1.
\]
Since $u\in\mathcal L^1_{\rm loc}(\Omega)$, applying
\eqref{eq:bootstrap-structure} once more with
$\gamma=1$ and $\vartheta=1-\alpha_0/2$ gives
\[
u\in\mathcal L^{\,1+\alpha_0/2}_{\rm loc}(\Omega).
\]
Thus we may take $\gamma=1+\alpha_0/2$ in Theorem~\ref{thm:boundary-continuity}, which depends only on $n$.

It remains to show $u$ is a classical solution to \eqref{eq:main-problem}.
Fix $x\in\Omega$.
The local $\mathcal L^\gamma$ bound implies that for sufficiently small $r>0$ and $\varepsilon>0$,
\[
\begin{aligned}
\int_{|h|<r}
\frac{|u_\varepsilon(x+h)-u_\varepsilon(x)|}{|h|^n}\,dh
&\le C\int_0^r\frac{\ell(s)^\gamma}{s}\,ds\\
&=\frac{C}{\gamma-1}|\log r|^{1-\gamma}
\to0
\qquad\text{as }r\to0^+,
\end{aligned}
\]
uniformly in $\varepsilon$. For fixed $r\in(0,1)$, the integral over
$\{r\le|h|<1\}$ converges as $\varepsilon\to0$,
by $u_\varepsilon(x)\to u(x)$ and
$u_\varepsilon\to u$ in $L^2(\mathbb R^n)$.
Combining this convergence with the uniform estimate
over $\{|h|<r\}$ and then letting $r\to0^+$, we obtain
\[\mathcal
L_0u_\varepsilon(x)
\to
\int_{B_1}\frac{u(x)-u(x+h)}{|h|^n}\,dh.
\]
The convolution term satisfies
\[
|(j*u_\varepsilon)(x)-(j*u)(x)|
\le\|j\|_2\|u_\varepsilon-u\|_2
\to0.
\]
%Finally, continuity of $u$ and $f$ in $\Omega$ gives\[u_\varepsilon(x)\to u(x),\qquad f_\varepsilon(x)\to f(x).\]
Passing to the limit in \eqref{eq:mollified} yields
\[
c_n\int_{B_1}\frac{u(x)-u(x+h)}{|h|^n}\,dh
-c_n(j*u)(x)+\rho_nu(x)
=\frac{4q}{n}u(x)\log u(x).
\]
Since $x\in\Omega$ was arbitrary, $u$ is a classical solution to
\eqref{eq:main-problem}.
\end{proof}

\section{Proof of Theorem~\ref{thm:main-introduction} (I)}
\label{sec:single-bubble}

\subsection{Blow-up of least-energy
	solutions}

For nonzero $v\in\mathbb H(\Omega)$, define the normalized critical
logarithmic Sobolev deficit by
\begin{equation*}
	%\label{rewrite-inequality}
	\mathcal G(v):=
	\frac1{A_*}\left(
	\frac n2\mathcal Q(v)-S(v)+A(v)\log\frac{A(v)}{A_*}
	\right)\ge0.
\end{equation*}
The nonnegativity follows from the sharp logarithmic Sobolev inequality
\cite{CV}.
%, also valid with $\Omega$ replaced by any bounded domain.We refer to $S(v)$ as the entropy of $v$.
We have $\mathcal G(tv)=t^2\mathcal G(v)$ for $t>0$.
It is easy to see that
\begin{equation}
	\label{eq:loglap-scaling}
	\mathcal L_\Delta\bigl[v(x_0+\lambda\,\cdot)\bigr](z)
	=(\mathcal L_\Delta v)(x_0+\lambda z)
	+2\log\lambda\,v(x_0+\lambda z),
\end{equation}
for $x_0\in\mathbb R^n$ and $\lambda>0$, understood in the weak sense
for $v\in\mathbb H(\Omega)$.%, with $\Omega$ replaceable by any bounded domain.
For $v_\lambda(z):=\lambda^{n/2}v(x_0+\lambda z)$, we have
$v_\lambda\in\mathbb H((\Omega-x_0)/\lambda)$ and
\[
A(v_\lambda)=A(v),\qquad
\frac n2\bigl(\mathcal Q(v_\lambda)-\mathcal Q(v)\bigr)
=S(v_\lambda)-S(v)=nA(v)\log\lambda.
\]
Consequently, $\mathcal G(v_\lambda)=\mathcal G(v)$.

To apply the spherical stability theorem of Chen, Lu and Tang
\cite{ChenLuTang}, we transfer the deficit to $\mathbb S^n$
by inverse stereographic projection.

Let $d\sigma$ be the surface measure on $\mathbb S^n$ and set
$d\mu_{\mathbb S}:=d\sigma/|\mathbb S^n|$. All $L^p$ norms on
$\mathbb S^n$ are taken with respect to this normalized measure.
With $K_n:=n|\mathbb S^n|/(2|\mathbb S^{n-1}|)$,
by Beckner's logarithmic Sobolev inequality \cite{Beckner1997} (see also \cite[Remark~4.4]{FernandezSaldana}), for nonzero $g\in L^2(\mathbb S^n, d\mu_{\mathbb S})$, 
\[
\begin{aligned}
	\mathcal G_{\mathbb S}(g)
	&:=K_n\iint_{\mathbb S^n\times\mathbb S^n}
	\frac{|g(\omega)-g(\eta)|^2}{|\omega-\eta|^n}
	\,d\mu_{\mathbb S}(\omega)d\mu_{\mathbb S}(\eta)\\
	&\quad-\int_{\mathbb S^n}g^2\log\frac{g^2}{\|g\|_2^2}\,d\mu_{\mathbb S}\ge0.
\end{aligned}
\]
%The form domain of the quadratic term consists of the functions in $L^2(d\mu_{\mathbb S})$ for which the double integral is finite. By Beckner's inequality \cite{Beckner1997} (see also \cite[Remark~4.4]{FernandezSaldana}),$\mathcal G_{\mathbb S}(g)\ge0$ for every nonzero $g$ in this domain.

Let $N=(0,\ldots,0,1)$. The inverse stereographic projection
$\mathcal S:\mathbb R^n\to\mathbb S^n\setminus\{N\}$
and its translated and scaled versions are
\[
\mathcal S(z):=\frac{(2z,|z|^2-1)}{1+|z|^2},
\qquad
\mathcal S_{x,\varepsilon}(y):=
\mathcal S\left(\frac{y-x}{\varepsilon}\right).
\]
For $U:=U_{x_0,\varepsilon_0}$ and $f\in L^2(\mathbb R^n)$, define
$\mathcal T_Uf$ on $\mathbb S^n\setminus\{N\}$ by
\[
(\mathcal T_Uf)\circ\mathcal S_{x_0,\varepsilon_0}=\frac fU.
\]
%In particular, $\mathcal T_UU=1$ almost everywhere on $\mathbb S^n$.

For $0<r<1$ and $w\in L^2(\mathbb R^n)$, define the truncated operator
\[
\mathcal L_{\Delta,r}w(x)
:=\left(\rho_n+2\log\frac1r\right)w(x)
-c_n\int_{|x-y|>r}\frac{w(y)}{|x-y|^n}\,dy.
\]

\begin{proposition}
	\label{prop:conformal-deficit}
	Let $v\in\mathbb H(\Omega)\setminus\{0\}$.
	Then %$\mathcal T_Uv$ belongs to the spherical form domain and
	\begin{equation*}
		%\label{eq:conformal-identities}
		\|\mathcal T_Uv\|_2^2=\frac{A(v)}{A_*},
		\qquad
		\mathcal G(v)=\mathcal G_{\mathbb S}(\mathcal T_Uv).
	\end{equation*}
	The first identity also holds for all $v\in L^2(\mathbb R^n)$.
\end{proposition}

\begin{proof}
It is easy to see that
	\[
		\int_{\mathbb R^n}\left(v\mathcal L_{\Delta,r}v
		-\frac{v^2}{U}\mathcal L_{\Delta,r}U\right)dx=\frac{c_n}{2}\iint_{|x-y|>r}
		\frac{U(x)U(y)}{|x-y|^n}
		\left(\frac{v(x)}{U(x)}-\frac{v(y)}{U(y)}\right)^2dx\,dy.
	\]
%	All terms are integrable because $v$ has bounded support and	$U(y)=O(|y|^{-n})$ at infinity.
	As $r\to0^+$,
	$\int_{\mathbb R^n}v\mathcal L_{\Delta,r}v\,dx\to\mathcal Q(v)$ and
	$\mathcal L_{\Delta,r}U\to\mathcal L_\Delta U$ uniformly on $\overline\Omega$.
	Monotone convergence on the right and the equation for $U$ give
	\begin{equation}
		\label{eq:ground-state-representation}
		\mathcal Q(v)-\frac4n\int_{\mathbb R^n}v^2\log U\,dx
		=\frac{c_n}{2}\iint_{\mathbb R^n\times\mathbb R^n}
		\frac{U(x)U(y)}{|x-y|^n}
		\left(\frac{v(x)}{U(x)}-\frac{v(y)}{U(y)}\right)^2dx\,dy.
	\end{equation}
	
	Set $g:=\mathcal T_Uv$, $\omega:=\mathcal S_{x_0,\varepsilon_0}(x)$,
	and $\eta:=\mathcal S_{x_0,\varepsilon_0}(y)$.
	The change of variables gives
	\[
	U(x)^2\,dx=A_*\,d\mu_{\mathbb S}(\omega),
	\qquad
	|\omega-\eta|^n
	=\frac{|\mathbb S^n|}{A_*}U(x)U(y)|x-y|^n.
	\]
	Thus $\|g\|_2^2=A(v)/A_*$. And
	\eqref{eq:ground-state-representation} becomes
	\begin{equation}
		\label{eq:conformal-quadratic-form}
		\begin{aligned}
			\frac{n}{2A_*}\mathcal Q(v)
			&=K_n\iint_{\mathbb S^n\times\mathbb S^n}
			\frac{|g(\omega)-g(\eta)|^2}{|\omega-\eta|^n}
			\,d\mu_{\mathbb S}(\omega)d\mu_{\mathbb S}(\eta)\\
			&\quad+\frac2{A_*}\int_{\mathbb R^n}v^2\log U\,dx.
		\end{aligned}
	\end{equation}
	%In particular, $g$ belongs to the spherical form domain.
	The identity
	\[
	\int_{\mathbb S^n}g^2\log\frac{g^2}{\|g\|_2^2}\,d\mu_{\mathbb S}
	=\frac{S(v)}{A_*}
	-\frac2{A_*}\int_{\mathbb R^n}v^2\log U\,dx
	-\frac{A(v)}{A_*}\log\frac{A(v)}{A_*}
	\]
and \eqref{eq:conformal-quadratic-form}	yield $\mathcal G(v)=\mathcal G_{\mathbb S}(g)$.
\end{proof}

For $0<q\le 1$, set
\[
c_q:=\inf_{\mathcal N_q}J_q,
\qquad
\mathscr A_*:=\{v\in\mathbb H(\Omega):A(v)=A_*\}.
\]
For $0<q<1$, let $u_q$ be a nonnegative least-energy solution and write
\begin{equation*}
	%\label{eq:vq-normalization}
	s_q:=\left(\frac{A_*}{A(u_q)}\right)^{1/2},
	\qquad v_q:=s_qu_q.
\end{equation*}
Put $\delta:=1-q$ and define
\[
\mathcal F_\delta(v)
:=\frac{n}{2A_*}\mathcal Q(v)-q\frac{S(v)}{A_*}
=\mathcal G(v)+\delta\frac{S(v)}{A_*},
\qquad v\in\mathscr A_*,\quad 0<q\le1.
\]
For $v\in\mathscr A_*$, the unique $t>0$ with $tv\in\mathcal N_q$ satisfies
\[
\mathcal Q(v)=\frac{2q}{n}\bigl(S(v)+A_*\log t^2\bigr),
\qquad \mathcal F_\delta(v)=q\log t^2.
\]
Since $J_q(tv)=qt^2A_*/n$, it follows that
\begin{equation}
	\label{eq:scalar-reduction-all-q}
	c_q=\frac{qA_*}{n}
	\exp\left(\frac1q\inf_{v\in\mathscr A_*}\mathcal F_\delta(v)\right),
	\qquad 0<q\le1.
\end{equation}

\begin{lemma}
	\label{lem:critical-level}
	We have $c_1=A_*/n$, and the infimum is not attained
	on $\mathcal N_1$.
\end{lemma}

\begin{proof}
	Since $\mathcal F_0=\mathcal G\ge0$ on $\mathscr A_*$,
	\eqref{eq:scalar-reduction-all-q} gives $c_1\ge A_*/n$.
	Choose $B_{2r}(x_0)\subset\Omega$ and
	$\chi\in C_c^\infty(B_{2r}(x_0))$ with $0\le\chi\le1$ and
	$\chi=1$ on $B_r(x_0)$.
	Let $U_\varepsilon:=U_{x_0,\varepsilon}$ and
	$w_\varepsilon:=\chi U_\varepsilon$, we obtain $A(w_\varepsilon)\to A_*$ as $\varepsilon\to0$.

	By \eqref{eq:ground-state-representation} and the identity
	\[
	S(w_\varepsilon)
	=2\int_{\mathbb R^n}w_\varepsilon^2\log U_\varepsilon\,dx
	+\int_{\mathbb R^n}U_\varepsilon^2\chi^2\log\chi^2\,dx,
	\]
	we have
	\[
	\begin{aligned}
		\mathcal G(w_\varepsilon)
		=\frac{nc_n}{4A_*}
		\iint_{\mathbb R^n\times\mathbb R^n}
		\frac{U_\varepsilon(x)U_\varepsilon(y)
		|\chi(x)-\chi(y)|^2}{|x-y|^n}\,dx\,dy-\frac1{A_*}
		\int_{\mathbb R^n}U_\varepsilon^2\chi^2\log\chi^2\,dx
		+\frac{A(w_\varepsilon)}{A_*}
		\log\frac{A(w_\varepsilon)}{A_*}.
	\end{aligned}
	\]
	Since $U_\varepsilon^2\,dx/A_*$ is a probability measure,
	Jensen's inequality for the convex function
	$t\mapsto t\log t$ gives
	\[
	\begin{aligned}
		\frac1{A_*}\int_{\mathbb R^n}
		U_\varepsilon^2\chi^2\log\chi^2\,dx
		&\ge
		\left(\frac1{A_*}\int_{\mathbb R^n}
		U_\varepsilon^2\chi^2\,dx\right)
		\log\left(\frac1{A_*}\int_{\mathbb R^n}
		U_\varepsilon^2\chi^2\,dx\right)\\
		&=\frac{A(w_\varepsilon)}{A_*}
		\log\frac{A(w_\varepsilon)}{A_*}.
	\end{aligned}
	\]
	Consequently,
	\[
	0\le\mathcal G(w_\varepsilon)
	\le\frac{nc_n}{4A_*}
	\iint_{\mathbb R^n\times\mathbb R^n}
	\frac{U_\varepsilon(x)U_\varepsilon(y)
	|\chi(x)-\chi(y)|^2}{|x-y|^n}\,dx\,dy.
	\]
	If $|x-y|<r/2$ and $\chi(x)\ne\chi(y)$, then both points lie in
	$B_{5r/2}(x_0)\setminus B_{r/2}(x_0)$. We obtain
	\[
	\begin{aligned}
	&\iint_{|x-y|<r/2}
	\frac{U_\varepsilon(x)U_\varepsilon(y)
	|\chi(x)-\chi(y)|^2}{|x-y|^n}\,dx\,dy\\
		\le & C\varepsilon^n
	\int_{B_{5r/2}(x_0)\setminus B_{r/2}(x_0)}
	\int_{B_{r/2}(x)}	\frac{|\chi(x)-\chi(y)|^2}{|x-y|^n}\,dy\,dx \le C\varepsilon^n.
\end{aligned}
	\]
	For $|x-y|\ge r/2$, we have
		\[
	\begin{aligned}
		\iint_{|x-y|\ge r/2}
		\frac{U_\varepsilon(x)U_\varepsilon(y)
		|\chi(x)-\chi(y)|^2}{|x-y|^n}\,dx\,dy\le
		2\int_{B_{2r}(x_0)}U_\varepsilon(x)
		\left(
		\int_{\substack{y\notin B_r(x_0)\\|x-y|\ge r/2}}
		\frac{U_\varepsilon(y)}{|x-y|^n}\,dy
		\right)dx.
	\end{aligned}
	\]
Using $U_\varepsilon(y)\le
C\varepsilon^{n/2}|y-x_0|^{-n}$ and Young's inequality,
we obtain
\[
\begin{aligned}
	\int_{\substack{y\notin B_r(x_0)\\|x-y|\ge r/2}}
	\frac{U_\varepsilon(y)}{|x-y|^n}\,dy&\le C\varepsilon^{n/2}
	\left(
	\int_{\mathbb R^n\setminus B_r(x_0)}
	\frac{dy}{|y-x_0|^{2n}}
	+\int_{\mathbb R^n\setminus B_{r/2}(x)}
	\frac{dy}{|x-y|^{2n}}
	\right)\\
	&\le C\varepsilon^{n/2}.
\end{aligned}
\]
Moreover, for $0<\varepsilon<r$,
\[
\begin{aligned}
	\int_{B_{2r}(x_0)}U_\varepsilon(x)\,dx
	&=\int_{B_{2r}(x_0)}
	\frac{\beta_n\varepsilon^{n/2}}
	{(\varepsilon^2+|x-x_0|^2)^{n/2}}\,dx\\
	&=C\varepsilon^{n/2}\int_0^{2r}
	\frac{t^{n-1}}{(\varepsilon^2+t^2)^{n/2}}\,dt\\&\le C\varepsilon^{n/2}(1+|\log\varepsilon|).
\end{aligned}
\]
	Hence
	\[
		\iint_{|x-y|\ge r/2}
		\frac{U_\varepsilon(x)U_\varepsilon(y)
		|\chi(x)-\chi(y)|^2}{|x-y|^n}\,dx\,dy
		\le C\varepsilon^n(1+|\log\varepsilon|).
	\]
	We therefore obtain
	$
	0\le\mathcal G(w_\varepsilon)
	\le C\varepsilon^n(1+|\log\varepsilon|)
	\to0.
	$

Since $(A_*/A(w_\varepsilon))^{1/2}w_\varepsilon
	\in\mathscr A_*$ and $\mathcal G(tv)=t^2\mathcal G(v)$
	for $t>0$,
	\[
	\begin{aligned}
		0\le\inf_{\mathscr A_*}\mathcal G
		\le\mathcal G\left(
		\left(\frac{A_*}{A(w_\varepsilon)}\right)^{1/2}
		w_\varepsilon\right)=\frac{A_*}{A(w_\varepsilon)}
		\mathcal G(w_\varepsilon)
		\to0.
	\end{aligned}
	\]
	Then \eqref{eq:scalar-reduction-all-q} yields $c_1=A_*/n$.

Any minimizer $u\in\mathcal N_1$ would satisfy $A(u)=A_*$ and
$\mathcal G(u)=0$. By the equality cases in Beckner's inequality
\cite{Beckner1997}, $\mathcal T_{U_{0,1}}u$ would be nonzero
almost everywhere on $\mathbb S^n$. This is a contradiction.
\end{proof}

\begin{proposition}
	\label{prop:exact-scalar-reduction}
	For every $q\in(0,1)$,
	\begin{equation}
		\label{eq:exact-scalar-reduction}
	\inf_{v\in\mathscr A_*}\mathcal F_\delta(v)
	=q\log\frac{c_q}{qc_1}
	=q\log\frac{A(u_q)}{A_*}
	=\mathcal F_\delta(v_q).
	\end{equation}
\end{proposition}
\begin{proof}
	Since $u_q=s_q^{-1}v_q\in\mathcal N_q$, by
	\cite{CV}, $s_q^{-1}$ is the unique
	positive number $t$ such that $tv_q\in\mathcal N_q$.
	 We have
	\[
	\mathcal F_\delta(v_q)
	=q\log s_q^{-2}
	=q\log\frac{A(u_q)}{A_*}.
	\]
	Notice $A(u_q)=nc_q/q$ and $c_1=A_*/n$,
	\eqref{eq:scalar-reduction-all-q} gives
	\[
	\inf_{v\in\mathscr A_*}\mathcal F_\delta(v)
	=q\log\frac{c_q}{qc_1}
	=q\log\frac{A(u_q)}{A_*}
	=\mathcal F_\delta(v_q).
	\]
\end{proof}

Then we can prove the least-energy
solution $u_q$ to \eqref{eq:main-problem} will blow up as $q\to1^-$.

\begin{lemma}
	\label{lem:vanishing-critical-deficit}
	As $q\to1^-$,
	\begin{equation}
		\label{eq:A-uq-to-Astar}
		c_q\to c_1,
		\qquad A(u_q)\to A_*,
		\qquad s_q\to1,
	\end{equation}
	and
	\[
	\mathcal G(v_q)\to0,
	\qquad \delta S(v_q)\to0.
	\]
	Moreover,
	\begin{equation*}
		%\label{eq:qualitative-blow-up}
		\|u_q\|_{L^\infty(\Omega)}\to\infty.
	\end{equation*}
\end{lemma}

\begin{proof}
	For $v\in\mathscr A_*$, since $dx/|\Omega|$ is a probability measure,
	Jensen's inequality for the convex function
	$t\mapsto t\log t$ gives
	\[
	\begin{aligned}
		\frac1{|\Omega|}\int_{\mathbb R^n}
		v^2\log v^2\,dx
		&\ge
		\left(\frac1{|\Omega|}\int_{\mathbb R^n}
		v^2\,dx\right)
		\log\left(\frac1{|\Omega|}\int_{\mathbb R^n}
		v^2\,dx\right)\\
		&=\frac{A_*}{|\Omega|}
		\log\frac{A_*}{|\Omega|}.
	\end{aligned}
	\]
	That is,	\begin{equation}
		\label{eq:entropy-lower-bound}
		\frac{S(v)}{A_*}\ge\log\frac{A_*}{|\Omega|}.
	\end{equation}
Since $v_q\in\mathscr A_*$ and $\mathcal G(v_q)\ge0$,
by \eqref{eq:entropy-lower-bound} and
\eqref{eq:exact-scalar-reduction}, we obtain
\[
\delta\log\frac{A_*}{|\Omega|}
\le\mathcal F_\delta(v_q)
=\inf_{\mathscr A_*}\mathcal F_\delta
\le\mathcal F_\delta(v)
=\mathcal G(v)+\delta\frac{S(v)}{A_*}
\]
for any $v\in\mathscr A_*$. Letting $\delta\to0^+$, we have
\[
0\le\liminf_{\delta\to0^+}\mathcal F_\delta(v_q)
\le\limsup_{\delta\to0^+}\mathcal F_\delta(v_q)
\le\mathcal G(v).
\]
Since $v\in\mathscr A_*$ is arbitrary and
$\inf_{\mathscr A_*}\mathcal G=0$ by Lemma~\ref{lem:critical-level},
we have $\mathcal F_\delta(v_q)\to0$.
	By \eqref{eq:exact-scalar-reduction},
	\begin{equation}
		\label{eq:deficit-exact-identity}
		\mathcal G(v_q)+\delta\frac{S(v_q)}{A_*}
		=q\log\frac{A(u_q)}{A_*}\to0,
	\end{equation}
	which implies \eqref{eq:A-uq-to-Astar}.
	Together with \eqref{eq:entropy-lower-bound}, this gives
	\[
	0\le\mathcal G(v_q)
	\le q\log\frac{A(u_q)}{A_*}
	-\delta\log\frac{A_*}{|\Omega|}
	\to0.
	\]
	Hence $\mathcal G(v_q)\to0$ and, by
	\eqref{eq:deficit-exact-identity}, $\delta S(v_q)\to0$.

	Suppose, on the contrary, that $\|u_{q_j}\|_\infty\le C$ for some $q_j\to1^-$, then
	we have $|S(u_{q_j})|\le C$.
	Since $u_{q_j}\in\mathcal N_{q_j}$, we have
	\[
	\mathcal Q(u_{q_j})=\frac{2q_j}{n}S(u_{q_j})\le C.
	\]
	Hence,
	$
	\mathcal E(u_{q_j},u_{q_j})
	\le\mathcal Q(u_{q_j})+CA(u_{q_j})\le C.
	$
	Thus $\|u_{q_j}\|_{\mathbb H(\Omega)}\le C$.
	By the compact embedding of $\mathbb H(\Omega)$ into $L^2(\Omega)$,
	after passing to a subsequence, we have
	\[
	u_{q_j}\rightharpoonup u\quad\text{in }\mathbb H(\Omega),
	\qquad
	u_{q_j}\to u\quad\text{in }L^2(\Omega).
	\]
	Consequently,
\[
A(u)=\lim_{j\to\infty}A(u_{q_j})=A_*,
\qquad
S(u)=\lim_{j\to\infty}S(u_{q_j}).
\]
By the weak lower semicontinuity of $\mathcal E$
and the strong $L^2$ convergence of $u_{q_j}$, 
we have
\[
\mathcal E(u,u)\le\liminf_{j\to\infty}
\mathcal E(u_{q_j},u_{q_j}),
\qquad
\mathcal Q(u_{q_j})-\mathcal E(u_{q_j},u_{q_j})
\to\mathcal Q(u)-\mathcal E(u,u).
\]
Hence, 
\[
\mathcal Q(u)\le\liminf_{j\to\infty}\mathcal Q(u_{q_j})
=\lim_{j\to\infty}\frac{2q_j}{n}S(u_{q_j})
=\frac2nS(u).
\]
	Since $A(u)=A_*$, the sharp logarithmic Sobolev inequality gives
	$\mathcal Q(u)\ge 2S(u)/n$. Hence
	\[
	\mathcal Q(u)=\frac2nS(u),
	\qquad J_1(u)=\frac{A(u)}n=\frac{A_*}n=c_1,
	\]
	which is a contradiction of Lemma~\ref{lem:critical-level}.
\end{proof}
%\subsection{Stability and bubble approximation}

\subsection{The limiting profile}

Firstly, we show a corollary of  Proposition~\ref{prop:conformal-deficit}.
Let
\begin{equation*}
	%\label{eq:critical-bubble-cone}
	\mathcal M:=\{aU_{x,\varepsilon}:
	a\in\mathbb R,\ x\in\mathbb R^n,\ \varepsilon>0\}.
\end{equation*}

\begin{corollary}
	\label{cor:euclidean-stability}
	There exists $c>0$, depending only on $n$, such that
	\begin{equation}
		\label{eq:euclidean-stability}
		\mathcal G(v)\ge c\inf_{\phi\in\mathcal M}\|v-\phi\|_2^2
	\end{equation}
	for every $v\in\mathbb H(\Omega)\setminus\{0\}$.
\end{corollary}

\begin{proof}
	Let
	\[
	\mathcal M_{\mathbb S}
	:=\{\varphi(\omega)= a(1-\zeta\cdot\omega)^{-n/2}:
	a\in\mathbb R,\ \zeta\in\mathbb R^{n+1},\ |\zeta|<1\}.
	\]
	For suitable $g$, Chen, Lu and Tang \cite[Theorem~1.6]{ChenLuTang} shows that
	\[
	\mathcal G_{\mathbb S}(g)
	\ge c\inf_{\varphi\in\mathcal M_{\mathbb S}}\|g-\varphi\|_2^2,
	\]
	where $c>0$ depends only on $n$. Set $U=U_{0,1}$ and $g=\mathcal T_Uv$.
	For $\varphi(\omega)=a(1-\zeta\cdot\omega)^{-n/2}
\in\mathcal M_{\mathbb S}$, we have
\[
(\mathcal T_U^{-1}\varphi)(z)
=U(z)\varphi(\mathcal S(z))
=aU(z)(1-\zeta\cdot\mathcal S(z))^{-n/2}.
\]
Recall that
\[
\mathcal S(z)=\frac{(2z,|z|^2-1)}{1+|z|^2},
\qquad
U(z)=\frac{\beta_n}{(1+|z|^2)^{n/2}}.
\]
Writing $\zeta=(\zeta',\zeta_{n+1})$, we obtain
\[
\begin{aligned}
(\mathcal T_U^{-1}\varphi)(z)
&=\frac{a\beta_n}{(1+|z|^2)^{n/2}}
\left(1-\frac{2\zeta'\cdot z+
\zeta_{n+1}(|z|^2-1)}{1+|z|^2}\right)^{-n/2}\\
&=a\beta_n\left((1-\zeta_{n+1})|z|^2
-2\zeta'\cdot z+1+\zeta_{n+1}\right)^{-n/2}.
\end{aligned}
\]
Setting
\[
x=\frac{\zeta'}{1-\zeta_{n+1}},
\qquad
\varepsilon=\frac{\sqrt{1-|\zeta|^2}}{1-\zeta_{n+1}},
\]
we obtain
\[
(\mathcal T_U^{-1}\varphi)(z)
=\frac{a}{(1-|\zeta|^2)^{n/4}}U_{x,\varepsilon}(z).
\]
Thus $\mathcal M_{\mathbb S}\subset\mathcal T_U(\mathcal M)$.
	By Proposition~\ref{prop:conformal-deficit},
we obtain
\[
\begin{aligned}
	\mathcal G(v)
	&=\mathcal G_{\mathbb S}(\mathcal T_Uv)
	\ge c\inf_{\varphi\in\mathcal M_{\mathbb S}}
	\|\mathcal T_Uv-\varphi\|_2^2\\
	&\ge c\inf_{\varphi\in\mathcal T_U(\mathcal M)}
	\|\mathcal T_Uv-\varphi\|_2^2\\
	&=c\inf_{\phi\in\mathcal M}
	\|\mathcal T_Uv-\mathcal T_U\phi\|_2^2\\&=c\inf_{\phi\in\mathcal M}
	\|\mathcal T_U(v-\phi)\|_2^2\\
	&=\frac c{A_*}\inf_{\phi\in\mathcal M}
	\|v-\phi\|_2^2.
\end{aligned}
\]
This proves \eqref{eq:euclidean-stability}.
\end{proof}
\begin{corollary}
	\label{cor:approximating-bubble}
	For $q$ sufficiently close to $1$, there are
	$\overline x_q\in\mathbb R^n$ and $\overline\varepsilon_q>0$
	such that $\overline U_q:=U_{\overline x_q,\overline\varepsilon_q}$ satisfies
	\begin{equation}
		\label{eq:L2-first-bubble}
		\|v_q-\overline U_q\|_2^2
		\le C\mathcal G(v_q)\to0.
	\end{equation}
\end{corollary}

\begin{proof}
	Since $A(v_q)=A_*$, then $\mathcal G(v_q)=0$ would give a
	minimizer of $J_1$ on $\mathcal N_1$, which is a contradiction of
	Lemma~\ref{lem:critical-level}. Thus $\mathcal G(v_q)>0$.
By \eqref{eq:euclidean-stability} we can choose $a_q\overline U_q\in\mathcal M$ with
	\[
	\|v_q-a_q\overline U_q\|_2^2
	\le C\mathcal G(v_q).
	\]
	Since $v_q\ge0$ and $\overline U_q>0$, we may take $a_q\ge0$.
Since $\|v_q\|_2=\|\overline U_q\|_2=\sqrt{A_*}$,
we have
\[
|a_q-1|\sqrt{A_*}
=\big|\|a_q\overline U_q\|_2-\|v_q\|_2\big|
\le\|v_q-a_q\overline U_q\|_2.
\]
Hence
\[
\begin{aligned}
\|v_q-\overline U_q\|_2
&\le\|v_q-a_q\overline U_q\|_2
+|a_q-1|\sqrt{A_*}\\
&\le2\|v_q-a_q\overline U_q\|_2.
\end{aligned}
\]
This proves \eqref{eq:L2-first-bubble}.
\end{proof}
%\subsection{Rescaling at a maximum point}

By Theorem~\ref{thm:boundary-continuity}, $u_q$ attains its maximum
in $\Omega$. Let $x_q$, $M_q$, and $\mu_q$ be as in
Theorem~\ref{thm:main-introduction}. 
By Lemma \ref{lem:vanishing-critical-deficit}, $M_q\to\infty$ and $\mu_q\to0$.
Define
\begin{equation}
	\label{eq:def-muq}
	\Omega_q:=\frac{\Omega-x_q}{\mu_q},
	\qquad
	V_q(z):=\frac{u_q(x_q+\mu_qz)}{M_q}.
\end{equation}
Thus $0\le V_q\le1$, $V_q(0)=1$, and $V_q=0$ outside $\Omega_q$.
The local Dini continuity of $u_q$ is preserved by rescaling. By
\eqref{eq:loglap-scaling}, we have
\begin{equation}
	\label{eq:Vq-equation}
	\begin{cases}
		\mathcal L_\Delta V_q=\dfrac{4q}{n}V_q\log V_q
		&\text{in }\Omega_q,\\
		V_q=0&\text{in }\mathbb R^n\setminus\Omega_q.
	\end{cases}
\end{equation}
Moreover,
\begin{equation}
	\label{eq:Vq-L2-upper}
	A(V_q)=M_q^{-2\delta}A(u_q)\le C.
\end{equation}

\begin{lemma}
	\label{lem:local-mass}
	There exists $c_0>0$ such that, for $q$ sufficiently close to $1$,
	\begin{equation}
		\label{eq:local-mass}
		\int_{B_1}V_q^2\,dz\ge c_0.
	\end{equation}
\end{lemma}
\begin{proof}
	Considering \eqref{eq:Vq-equation} at $x=0$ we have
	\[
	0=c_n\int_{B_1}\frac{1-V_q(z)}{|z|^n}\,dz
	-c_n\int_{\mathbb R^n\setminus B_1}\frac{V_q(z)}{|z|^n}\,dz
	+\rho_n.
	\]
	And \eqref{eq:Vq-L2-upper} imply
	\[
	\int_{B_1}\frac{1-V_q(z)}{|z|^n}\,dz\le C.
	\]
	Choose $r_0\in(0,1)$ with
	$|\mathbb S^{n-1}|\log(1/r_0)>C+1$. Then
	\[
\begin{aligned}
	\int_{B_1\setminus B_{r_0}}\frac{V_q(z)}{|z|^n}\,dz
	&=\int_{B_1\setminus B_{r_0}}\frac{dz}{|z|^n}
	-\int_{B_1\setminus B_{r_0}}\frac{1-V_q(z)}{|z|^n}\,dz\\
	&\ge |\mathbb S^{n-1}|\log(1/r_0)-C>1.
\end{aligned}
\]
Thus,
\[
1\le\int_{B_1\setminus B_{r_0}}\frac{V_q(z)}{|z|^n}\,dz
\le\|V_q\|_{L^2(B_1)}
\left(\int_{B_1\setminus B_{r_0}}|z|^{-2n}\,dz\right)^{1/2},
\]
which implies \eqref{eq:local-mass}.
\end{proof}
\begin{remark}
We have
	\begin{equation}
		\label{eq:peak-height-power-limit}
		M_q^\delta\to1,\ \ \ \ \ A(V_q)\to A_*.
	\end{equation}
In fact, since $s_q\to1$ and $M_q\ge1$ for $q$ close to $1$,
\eqref{eq:local-mass} gives
\[
0<c\le\int_{B_{\mu_q}(x_q)}v_q^2\,dx
=s_q^2M_q^{2\delta}\int_{B_1}V_q^2\,dz\le A_*.
\]
Since $t\log t\ge-1/e$ for $t\ge0$, we have
\[
\begin{aligned}
S(v_q)
&=\int_{B_{\mu_q}(x_q)}v_q^2\log v_q^2\,dx
+\int_{\Omega\setminus B_{\mu_q}(x_q)}
v_q^2\log v_q^2\,dx\\
&\ge\int_{B_{\mu_q}(x_q)}v_q^2\log v_q^2\,dx
-\frac{|\Omega|}{e}.
\end{aligned}
\]
Applying Jensen's inequality to $v_q^2$ with respect to
the probability measure $dx/|B_{\mu_q}(x_q)|$, we obtain
\[
\begin{aligned}
	\int_{B_{\mu_q}(x_q)}v_q^2\log v_q^2\,dx
	&\ge\left(\int_{B_{\mu_q}(x_q)}v_q^2\,dx\right)
	\log\left(\frac{\int_{B_{\mu_q}(x_q)}v_q^2\,dx}
	{|B_1|\mu_q^n}\right)\\
	&=\int_{B_{\mu_q}(x_q)}v_q^2\,dx\cdot\log\frac1{\mu_q^n}
	+\left(\int_{B_{\mu_q}(x_q)}v_q^2\,dx\right)
	\log\left(\frac{\int_{B_{\mu_q}(x_q)}v_q^2\,dx}{|B_1|}\right)\\
	&\ge c\log\frac1{\mu_q^n}-C.
\end{aligned}
\]
Since $\mu_q=M_q^{-2q/n}$, we have
\begin{equation*}
	S(v_q)\ge c\log\frac1{\mu_q^n}-C\ge c'\log M_q-C.
\end{equation*}
Then $\delta S(v_q)\to0$ implies  \eqref{eq:peak-height-power-limit}. \end{remark}

Under the rescaling \eqref{eq:def-muq}, the bubble $\overline U_q$
given by \eqref{eq:L2-first-bubble} has parameters
\[
\xi_q:=\frac{\overline x_q-x_q}{\mu_q},
\qquad
\lambda_q:=\frac{\overline\varepsilon_q}{\mu_q}.
\]

\begin{lemma}
	\label{lem:bubble-parameter-compactness}
	There are $0<\lambda_-<\lambda_+<\infty$ and $R>0$ such that
	\begin{equation}
		\label{eq:bubble-param-bounds}
		\lambda_-\le\lambda_q\le\lambda_+,
		\qquad |\xi_q|\le R
	\end{equation}
	for $q$ sufficiently close to $1$.
\end{lemma}

\begin{proof}
Set
\[
\begin{aligned}
	U_q(z)&:=\mu_q^{n/2}\overline U_q(x_q+\mu_q z)
	=\frac{\beta_n(\mu_q\overline\varepsilon_q)^{n/2}}
	{(\overline\varepsilon_q^2+|x_q+\mu_q z-\overline x_q|^2)^{n/2}}=U_{\xi_q,\lambda_q}(z).
\end{aligned}
\]
A change of variables gives
$\|s_qM_q^\delta V_q-U_q\|_2=\|v_q-\overline U_q\|_2$.
Thus by \eqref{eq:L2-first-bubble} and \eqref{eq:peak-height-power-limit},
\begin{equation}
	\label{eq:Vq-bubble-close}
	\|V_q-U_q\|_2
	\le|1-s_qM_q^\delta|\|V_q\|_2+\|v_q-\overline U_q\|_2
	\to0.
\end{equation}
Notice that \eqref{eq:local-mass} and \eqref{eq:Vq-bubble-close} give
	$\liminf_{q\to1^-}\|U_q\|_{L^2(B_1)}>0$.
	Since $\|U_q\|_\infty=\beta_n\lambda_q^{-n/2}$,
	we have $\lambda_q\le C$.
	
	If $\lambda_q\to0$ along a subsequence, then
	\[
	\|U_q\|_{L^2(B_{\lambda_q}(\xi_q))}
	=\|U_{0,1}\|_{L^2(B_1)}>0,
	\qquad
	\|V_q\|_{L^2(B_{\lambda_q}(\xi_q))}
	\le |B_1|^{1/2}\lambda_q^{n/2}\to0,
	\]
which is a contradiction of \eqref{eq:Vq-bubble-close}.
On the other hand, if  $|\xi_q|\to\infty$, then $U_q\to0$ uniformly on $B_1$, which is also a contradiction.
\end{proof}

Write $d(x):=\operatorname{dist}(x,\partial\Omega)$ for $x\in\Omega$.
\begin{proposition}
	\label{prop:boundary-separation}
	As $q\to1^-$,
	\begin{equation}
		\label{eq:boundary-separation}
		\frac{d(x_q)}{\mu_q}\to\infty.
	\end{equation}
\end{proposition}

\begin{proof}
We assume by contradiction that $d(x_q)/\mu_q\le C$ along a subsequence.
	Choose $P_q\in\partial\Omega$ with $|P_q-x_q|=d(x_q)$, and let
	$\nu_q$ be the exterior unit normal at $P_q$.
Define $z_q:=\frac{P_q-x_q}{\mu_q}+\nu_q$.  Then $|z_q|\le C+1$. The uniform exterior sphere condition gives
	\[
B_{1/2}(z_q)\subset\Omega_q^c
	\]
	for $q$ close to $1$.
	Since $V_q=0$ on this ball,
	\[
	\int_{B_{1/2}(z_q)}U_q^2\,dz
	\le\|V_q-U_q\|_2^2\to0.
	\]
But by \eqref{eq:bubble-param-bounds} we have	$U_q\ge c>0$ on $B_{1/2}(z_q)$, which is a contradiction.
\end{proof}

\begin{proof}[Proof of Theorem~\ref{thm:main-introduction} (I)]
	By Lemma \ref{lem:vanishing-critical-deficit} we have $M_q\to\infty$. Now we prove the rest.
	
By	\eqref{eq:bubble-param-bounds},	as $q\to1^-$, we have, up to a subsequence,
	$(\xi_q,\lambda_q)\to(\xi,\lambda)$ and $\lambda>0$.
	Then \eqref{eq:Vq-bubble-close} gives
	\[
	V_q\to V:=U_{\xi,\lambda}
	\qquad\text{strongly in }L^2(\mathbb R^n).
	\]
Fix $R>0$. By \eqref{eq:boundary-separation},
	$B_{8R}\subset\Omega_q$ for $q$ close to $1$.
	The integral defining $\mathcal L_0$ in Section~\ref{sec:regularity}
	is well defined for $V_q$ in $\Omega_q$ by local Dini continuity.
	With $j$ as in Section~\ref{sec:regularity}, \eqref{eq:Vq-equation} becomes
	\[
	\mathcal L_0V_q
	=\frac{4q}{nc_n}V_q\log V_q+j*V_q-\frac{\rho_n}{c_n}V_q.
	\]
	The right-hand side is uniformly bounded, since $0\le V_q\le1$ and
	$\|j*V_q\|_\infty\le\|j\|_2\|V_q\|_2\le C$.
	By \cite[Theorem~4.6]{MA}, there exist $\alpha\in(0,1)$ and $C_R>0$,
	independent of $q$, such that
	\[
	|V_q(x)-V_q(y)|\le C_R\ell(|x-y|)^\alpha,
	\qquad x,y\in B_R.
	\]
	It follows that $V_q\to V$ locally uniformly along this subsequence.
	Consequently, $0\le V\le1$ and $V(0)=1$.
	
	The bubble $U_{\xi,\lambda}$ has its unique maximum at $\xi$,
	with value $\beta_n\lambda^{-n/2}$.
	Hence $\xi=0$, $\lambda=\beta_n^{2/n}$, and
	\[
	V=U_{0,\beta_n^{2/n}}=V_*.
	\]
	Since every sequence of $V_q$ admits a subsequence with the limit $V$,
we conclude the proof. 
	\end{proof}
\begin{remark}
By the proof above we have
\begin{equation}
	\label{eq:approximating-vs-peak-parameters}
	\overline\varepsilon_q\sim\beta_n^{2/n}\mu_q,
	\qquad
	|\overline x_q-x_q|=o(\mu_q).
\end{equation}
\end{remark}

\section{Proof of Theorem~\ref{thm:main-introduction} (II)}
\label{sec:precise-upper-bound}
\begin{proposition}
	\label{prop:global-bubble-bound}
	There exists $C>0$ such that, for $q$ sufficiently close to $1$,
	\begin{equation}
		\label{eq:Vq-global-bound}
		V_q(z)\le C(1+|z|^2)^{-n/2},
		\qquad z\in\mathbb R^n.
	\end{equation}
	Consequently, for every $x\in\mathbb R^n$,
	\begin{equation}
		\label{eq:uq-global-bound}
		u_q(x)
		\le CM_q\left(1+\frac{|x-x_q|^2}{\mu_q^2}\right)^{-n/2}
		\le C\left(\frac{\mu_q}{\mu_q^2+|x-x_q|^2}\right)^{n/2}.
	\end{equation}
\end{proposition}

\begin{proof}
Set $g_q:=\mathcal T_{V_*}V_q$. By the definition of
$\mathcal T_{V_*}$,
\[
g_q\left(\mathcal S_{0,\beta_n^{2/n}}(z)\right)
=\frac{V_q(z)}{V_*(z)}.
\]
Since $V_q\in C(\mathbb R^n)$ and $V_*>0$, we have
$g_q\in C(\mathbb S^n\setminus\{N\})$.
Moreover, $V_q$ has bounded support and
$\mathcal S_{0,\beta_n^{2/n}}(z)\to N$ as $|z|\to\infty$.
Thus $g_q$ vanishes in a punctured neighborhood of $N$.
Setting $g_q(N):=0$, we obtain $g_q\in C(\mathbb S^n)$. Moreover,
	\[
	\|g_q-1\|_2^2
	=\frac1{A_*}\|V_q-V_*\|_{L^2(\mathbb R^n)}^2\to0.
	\]

	Now we prove $H_q:=\max_{\omega\in\mathbb S^n}g_q(\omega)$ is bounded. For $z\in\Omega_q$, the pointwise integral representation gives
	\[
	\begin{aligned}
		\mathcal L_\Delta V_q(z)-\frac{V_q(z)}{V_*(z)}\mathcal L_\Delta V_*(z)
		&=c_n\int_{\mathbb R^n}\frac{V_*(y)}{|z-y|^n}
		\left(\frac{V_q(z)}{V_*(z)}-\frac{V_q(y)}{V_*(y)}\right)dy.
	\end{aligned}
	\]
	Multiplying by $n/(2V_*(z))$, using the equations for $V_q,V_*$ and
	changing variables as in Proposition~\ref{prop:conformal-deficit}, we obtain,
	for $\omega=\mathcal S_{0,\beta_n^{2/n}}(z)$,
	\begin{equation}
		\label{eq:spherical-profile-equation}
		2K_n\int_{\mathbb S^n}
		\frac{g_q(\omega)-g_q(\eta)}{|\omega-\eta|^n}\,d\mu_{\mathbb S}(\eta)
		=2q\,g_q(\omega)\log g_q(\omega)
		-2\delta g_q(\omega)\log V_*(z).
	\end{equation}
	Since $|z|\le\operatorname{diam}(\Omega)/\mu_q$ on $\Omega_q$, by \eqref{eq:peak-height-power-limit},
	\[
	0\le-2\delta\log V_*(z)
	\le C\delta+2n\delta\log\frac1{\mu_q}
	\to0
	\]
	uniformly.

	Suppose on the contrary that $H_q\to\infty$ along a sequence of 
$q\to1^-$, and choose a maximum point $\omega_q$ of $g_q$.
Since $H_q>0$, we have
$\omega_q\in\mathcal S_{0,\beta_n^{2/n}}(\Omega_q)$,
and \eqref{eq:spherical-profile-equation} holds at $\omega_q$.

Since $g_q(\eta)\le H_q$, dividing
\eqref{eq:spherical-profile-equation} at $\omega_q$
by $H_q$, we obtain, for $0<r<1$,
\[
\begin{aligned}
2q\log H_q+o(1)
&\ge 2K_n\int_{|\omega_q-\eta|>r}
\frac{1-H_q^{-1}g_q(\eta)}{|\omega_q-\eta|^n}
\,d\mu_{\mathbb S}(\eta)\\
&=2K_n(1-H_q^{-1})
\int_{|\omega_q-\eta|>r}
\frac{d\mu_{\mathbb S}(\eta)}{|\omega_q-\eta|^n}-2K_nH_q^{-1}
\int_{|\omega_q-\eta|>r}
\frac{g_q(\eta)-1}{|\omega_q-\eta|^n}
\,d\mu_{\mathbb S}(\eta).
\end{aligned}
\]

For the first integral, spherical polar coordinates give
\[
\begin{aligned}
2K_n\int_{|\omega_q-\eta|>r}
\frac{d\mu_{\mathbb S}(\eta)}{|\omega_q-\eta|^n}
&=n\int_r^2\frac1t
\left(1-\frac{t^2}{4}\right)^{(n-2)/2}\,dt\\
&=n\int_r^1\frac{dt}{t}+O(1)
=n\log\frac1r+O(1).
\end{aligned}
\]
For the second integral, we have
\[
\begin{aligned}
\left|
\int_{|\omega_q-\eta|>r}
\frac{g_q(\eta)-1}{|\omega_q-\eta|^n}
\,d\mu_{\mathbb S}(\eta)
\right|
&\le \|g_q-1\|_2
\left(
\int_{|\omega_q-\eta|>r}
\frac{d\mu_{\mathbb S}(\eta)}{|\omega_q-\eta|^{2n}}
\right)^{1/2}\\
&= \|g_q-1\|_2
\left(
\frac{|\mathbb S^{n-1}|}{|\mathbb S^n|}
\int_r^2 t^{-n-1}
\left(1-\frac{t^2}{4}\right)^{(n-2)/2}\,dt
\right)^{1/2}\\
&\le Cr^{-n/2}\|g_q-1\|_2.
\end{aligned}
\]
Combining these estimates yields
\[
2q\log H_q+o(1)
\ge(1-H_q^{-1})\left(n\log\frac1r-C\right)
-CH_q^{-1}r^{-n/2}\|g_q-1\|_2.
\]
Fix $a\in(0,1)$ and choose $r=aH_q^{-2/n}$ so that
\[
n\log\frac1r=2\log H_q+n\log\frac1a,
\qquad
H_q^{-1}r^{-n/2}=a^{-n/2}.
\]
Since $q\le1$, it follows that
\[
\begin{aligned}
o(1)
&\ge(1-H_q^{-1})\left(n\log\frac1a-C\right)
-\frac{2\log H_q}{H_q}
-Ca^{-n/2}\|g_q-1\|_2.
\end{aligned}
\]
Letting $q\to1^-$ and using $H_q\to\infty$ and
$\|g_q-1\|_2\to0$, we obtain
\[
0\ge n\log\frac1a-C,
\]
a contradiction for sufficiently small $a$.

Therefore $H_q\le C$, and hence $V_q\le CV_*$,
which proves \eqref{eq:Vq-global-bound}.
By rescaling,  \eqref{eq:uq-global-bound} is obvious.
\end{proof}

\begin{lemma}
	\label{lem:entropy-sharp-lower}
	Set $\sigma_*:=S(U_{0,1})/A_*$. As $q\to1^-$,
	\begin{equation}
		\label{eq:entropy-sharp-lower-epsilon}
		\frac{S(v_q)}{A_*}
		=\log\frac1{\overline\varepsilon_q^n}+\sigma_*+o(1).
	\end{equation}
\end{lemma}

\begin{proof}
	By \eqref{eq:Vq-global-bound} and $0\le V_q\le1$,
	\[
	|V_q^2\log V_q^2|
	\le C V_q^{3/2}
	\le C(1+|z|^2)^{-3n/4}.
	\]
	Since $V_q\to V_*$ locally uniformly, the dominated convergence theorem gives
	$S(V_q)\to S(V_*)$. By \eqref{eq:peak-height-power-limit} and the
	scaling of $V_*=U_{0,\beta_n^{2/n}}$,
	\[
	\frac{S(V_q)}{A(V_q)}
	\longrightarrow\frac{S(V_*)}{A_*}
	=\sigma_*-2\log\beta_n.
	\]
	Using $A(v_q)=A_*$ and changing variables, we obtain
	\[
	\frac{S(v_q)}{A_*}
	=\frac{S(V_q)}{A(V_q)}
	+\log\frac{A_*}{\mu_q^n A(V_q)}
	=\log\frac1{\beta_n^2\mu_q^n}+\sigma_*+o(1).
	\]
	Then \eqref{eq:entropy-sharp-lower-epsilon} follows from \eqref{eq:approximating-vs-peak-parameters}.
\end{proof}

Notice that $d(x_q)/\mu_q\to\infty$ in \eqref{eq:boundary-separation}
does not rule out $d(x_q)\to0$. We therefore need estimates in the center of the bubble.

\begin{lemma}
	\label{lem:I-Omega-boundary-growth}
	There are constants $c,C>0$, depending only on $\Omega$ and $n$, such that
	\begin{equation}
		\label{eq:I-Omega-asymp-boundary}
		c\,d(x)^{-n}\le I_\Omega(x)\le C\,d(x)^{-n}
		\qquad(x\in\Omega).
	\end{equation}
	Moreover, $I_\Omega$ is continuous in $\Omega$, and
	$\emptyset\ne\mathcal A_\Omega\subset\Omega$.
\end{lemma}

\begin{proof}
	Since $B_{d(x)}(x)\subset\Omega$,
	\[
	I_\Omega(x)\le\int_{|y-x|\ge d(x)}|x-y|^{-2n}\,dy
	\le Cd(x)^{-n}.
	\]
	For small $d(x)$, the exterior cone condition gives
	\[
	|\Omega^c\cap B_{Cd(x)}(x)|\ge c d(x)^n,
	\qquad
	I_\Omega(x)\ge (Cd(x))^{-2n}
	|\Omega^c\cap B_{Cd(x)}(x)|\ge c'd(x)^{-n}.
	\]
	The remaining part is obvious.
\end{proof}

For $x_0\in\Omega$ and $\varepsilon>0$, define
\[
m_{x_0,\varepsilon}:=\frac1{A_*}\int_{\Omega^c}U_{x_0,\varepsilon}^2\,dy
=\frac{\beta_n^2\varepsilon^n}{A_*}
\int_{\Omega^c}\frac{dy}{(\varepsilon^2+|y-x_0|^2)^n}.
\]
Denote $b(x):=\beta_n^2 I_\Omega(x)/A_*$ and $b_*:=\beta_n^2 I_*/A_*$.

\begin{lemma}
	\label{lem:exterior-bubble-mass}
	For $x_0\in\Omega$ and $0<\varepsilon\le d(x_0)/2$, we have
	\begin{equation}
		\label{eq:mxe-expansion}
		m_{x_0,\varepsilon}
		=b(x_0)\varepsilon^n
		\left[1+O\left(\frac{\varepsilon^2}{d(x_0)^2}\right)\right],
		\qquad
		c\left(\frac\varepsilon{d(x_0)}\right)^n
		\le m_{x_0,\varepsilon}\le
		C\left(\frac\varepsilon{d(x_0)}\right)^n
	\end{equation}
	uniformly.
\end{lemma}

\begin{proof}
	For $y\in\Omega^c$, let $r=|y-x_0|\ge d(x_0)$. Then
	\[
	0\le r^{-2n}-(\varepsilon^2+r^2)^{-n}
	\le n\frac{\varepsilon^2}{d(x_0)^2}r^{-2n},
	\qquad
	(\varepsilon^2+r^2)^{-n}\ge(5/4)^{-n}r^{-2n}.
	\]
Then by	\eqref{eq:I-Omega-asymp-boundary} we have \eqref{eq:mxe-expansion}.
\end{proof}

%^Truncating a bubble with exterior mass fraction $m$ produces a deficit of order $m\log(1/m)$. To see how this term arises, we first estimate the exterior part of the bubble and its interaction with functions in $\mathbb H(\Omega)$.

\begin{lemma}
	\label{lem:exterior-bubble-estimates}
	Let $x_0\in\Omega$, $0<\varepsilon\le d(x_0)/2$, and set
	\[
	U:=U_{x_0,\varepsilon},\qquad
	U_{\mathrm{ext}}:=U\mathbf1_{\Omega^c}.
	\]
	Let $U_{\mathrm{ext},R}:=U_{\mathrm{ext}}\mathbf1_{B_R(x_0)}$.
	Then
		\begin{equation}
		\label{eq:exterior-bubble-estimates}
		0\le\mathcal G(U_{\mathrm{ext}})\le Cm_{x_0,\varepsilon},
		\qquad
		\|\mathcal L_\Delta U_{\mathrm{ext}}\|_{L^2(\Omega)}^2\le Cm_{x_0,\varepsilon},
	\end{equation}
where $C$ is independent of $x_0$ and $\varepsilon$.
	For every nonnegative $v\in\mathbb H(\Omega)$, we also have $\mathcal G(v+U_{\mathrm{ext}})\ge0$.
\end{lemma}

\begin{proof}
	Put $d=d(x_0)$, $\tau=\varepsilon/d$, and
	$\widetilde\Omega=(\Omega-x_0)/d$. The function
	\[
	f(z):=\beta_n\mathbf1_{\widetilde\Omega^c}(z)
	(\tau^2+|z|^2)^{-n/2}
	\]
	satisfies
	\begin{equation}
		\label{eq:exterior-tail-scaling}
		B_1\subset \widetilde\Omega,\qquad
		U_{\mathrm{ext}}(x_0+dz)=d^{-n/2}\tau^{n/2}f(z),\qquad
		c\le\|f\|_2^2\le C.
	\end{equation}
	The last bounds follow from \eqref{eq:mxe-expansion}.
	Since $f=0$ on $B_1$ and $0\le f(z)\le C|z|^{-n}$ elsewhere,
	\[
	\|f\|_\infty+\|f\|_{4/3}+\|f\|_2
	+\int_{\mathbb R^n}f^2|\log f^2|\,dz\le C.
	\]

	For $R\ge2$, let $f_R=f\mathbf1_{B_R}$.
	Then $f_R\in BV(\mathbb R^n)$,  with distributional gradient $Df_R$ and total variation
	measure $|Df_R|$. Let $\mathcal H^{n-1}$ denote the $(n-1)$-dimensional
	Hausdorff measure. Smoothness of $\partial\Omega$ gives, uniformly in $x_0$,
	\[
	\mathcal H^{n-1}(\partial\widetilde\Omega\cap B_r)\le Cr^{n-1}\quad(r\ge1),
	\qquad
	\int_{\partial\widetilde\Omega}|z|^{-n}\,d\mathcal H^{n-1}(z)
	\le C\sum_{k\ge0}2^{-kn}2^{k(n-1)}\le C.
	\]
	Then
	\[
	|Df_R|(\mathbb R^n)
	\le C\int_{|z|\ge1}|z|^{-n-1}\,dz
	+C\int_{\partial\widetilde\Omega}|z|^{-n}\,d\mathcal H^{n-1}(z)+CR^{-1}
	\le C.
	\]
And therefore
	\[
	\|f_R(\cdot+h)-f_R\|_2^2
	\le2\|f_R\|_\infty|Df_R|(\mathbb R^n)|h|\le C|h|.
	\]
	In particular, $f_R\in\mathbb H(B_R)$. Notice that 
	$j\in L^{4/3}(\mathbb R^n)$, then $\mathcal L_\Delta f_R:=\lim_{r\to0}\mathcal L_{\Delta,r}f_R$
	exists in $L^2(\mathbb R^n)$. Then the Minkowski's and Young's inequalities give
	\begin{equation*}
		%\label{eq:BV-loglap-L2-bound}
		\begin{aligned}
			\|\mathcal L_\Delta f_R\|_2
			&\le C\int_{|h|<1}\frac{\|f_R-f_R(\cdot+h)\|_2}{|h|^n}\,dh
			+C\|f_R\|_{4/3}+C\|f_R\|_2\\
			&\le C.
		\end{aligned}
	\end{equation*}
	As $R\to\infty$, $f_R\to f$ in $L^{4/3}\cap L^2$. Then	\[
	\mathcal L_\Delta f:=\lim_{R\to\infty}\mathcal L_\Delta f_R
	\quad\text{in }L^2(\mathbb R^n),
	\qquad \|\mathcal L_\Delta f\|_2\le C.
	\]
	Consequently,
	\[
	\mathcal Q(f_R)=\int_{\mathbb R^n}f_R\mathcal L_\Delta f_R\,dz
	\rightarrow\int_{\mathbb R^n}f\mathcal L_\Delta f\,dz.
	\]
	Since $S(f_R)\to S(f)$, we have
	$0\le\mathcal G(f):=\lim_{R\to\infty}\mathcal G(f_R)\le C$.

	By \eqref{eq:exterior-tail-scaling},
	$U_{\mathrm{ext},dR}(x_0+dz)=d^{-n/2}\tau^{n/2}f_R(z)$.
	The dilation invariance and homogeneity of $\mathcal G$ give, after passing to the limit,
	\[
	\mathcal G(U_{\mathrm{ext}})=\tau^n\mathcal G(f),
	\qquad
	A_*m_{x_0,\varepsilon}=\tau^n\|f\|_2^2.
	\]
	By \eqref{eq:loglap-scaling},
	\[
	\mathcal L_\Delta U_{\mathrm{ext},dR}(x_0+dz)
	=d^{-n/2}\tau^{n/2}\bigl(\mathcal L_\Delta f_R(z)-2\log d\,f_R(z)\bigr).
	\]
Since $f=0$ in $\widetilde\Omega$,
	\[
	\|\mathcal L_\Delta U_{\mathrm{ext}}\|_{L^2(\Omega)}^2
	=\tau^n\|\mathcal L_\Delta f\|_{L^2(\widetilde\Omega)}^2
	\le C\tau^n\le Cm_{x_0,\varepsilon}.
	\]
	This proves \eqref{eq:exterior-bubble-estimates}.

	For large $R$, both $v$ and $U_{\mathrm{ext},R}$ belong to
	$\mathbb H(B_R(x_0))$. Then
	\[
	\mathcal E_L(v,U_{\mathrm{ext},R})
	=\lim_{r\to0}\int_{\mathbb R^n}v\mathcal L_{\Delta,r}U_{\mathrm{ext},R}\,dx
	=\int_{\mathbb R^n}v\mathcal L_\Delta U_{\mathrm{ext},R}\,dx.
	\]
Let $R\to\infty$ in the above. Then the last assertion holds.
\end{proof}

\begin{proposition}
	\label{prop:normalized-truncated-bubble}
	For $x_0\in\Omega$ and $0<\varepsilon\le d(x_0)/2$, set
	$U:=U_{x_0,\varepsilon}$, and
	\[
	v_{x_0,\varepsilon}:=\frac{U\mathbf1_\Omega}{\sqrt{1-m_{x_0,\varepsilon}}}.
	\]
	Then $v_{x_0,\varepsilon}\in\mathscr A_*$, and, as $m_{x_0,\varepsilon}\to0$,
	\begin{align}
		\mathcal G(v_{x_0,\varepsilon})
		&=m_{x_0,\varepsilon}\log\frac{1}{m_{x_0,\varepsilon}}+O(m_{x_0,\varepsilon}),
		\label{eq:G-zxe}\\
		\frac{S(v_{x_0,\varepsilon})}{A_*}
		&=\log\frac1{\varepsilon^n}+\sigma_*+O(\sqrt{ m_{x_0,\varepsilon}}).
		\label{eq:S-zxe}
	\end{align}
	For every nonnegative $v\in\mathscr A_*$,
	\begin{equation}
		\label{eq:exterior-completion-lower}
		\mathcal G(v)
		\ge m_{x_0,\varepsilon}\log\frac{1}{m_{x_0,\varepsilon}}-Cm_{x_0,\varepsilon}-C\sqrt{ m_{x_0,\varepsilon}}\,\|v-U\|_2.
	\end{equation}
	Here all error bounds are uniform for $x_0\in\Omega$ and
	$0<\varepsilon\le d(x_0)/2$.
\end{proposition}

\begin{proof}
	Write $w:=U\mathbf1_\Omega$ and $U_{\mathrm{ext}}:=U-w$.
	Since $w$ is a bounded BV function with bounded support, by Lemma~\ref{lem:exterior-bubble-estimates} we have
	$w\in\mathbb H(\Omega)$ and $\mathcal L_\Delta w\in L^2(\mathbb R^n)$.
	As $A(w)=A_*(1-m_{x_0,\varepsilon})$, we have $v_{x_0,\varepsilon}\in\mathscr A_*$.

	For large $R$, $U\mathbf1_{B_R(x_0)}=w+U_{\mathrm{ext},R}$.
	By Lemma~\ref{lem:exterior-bubble-estimates},
	\[
	\mathcal L_\Delta(U\mathbf1_{B_R(x_0)})\rightarrow
	\mathcal L_\Delta w+\mathcal L_\Delta U_{\mathrm{ext}}
	\quad\text{in } L^2(\mathbb R^n).
	\]
	Since $U(y)=O(|y|^{-n})$ at infinity, the pointwise integral on the
	left converges to $\mathcal L_\Delta U$. Moreover, by symmetry on bounded supports,
	\[
	\int_{\mathbb R^n} U_{\mathrm{ext}}\mathcal L_\Delta w\,dx
	=\int_{\mathbb R^n}w\mathcal L_\Delta U_{\mathrm{ext}}\,dx.
	\]
	Testing the equation 
	\[
	\mathcal{L}_\Delta U=\frac4n U\log U
	\qquad\text{in }\mathbb R^n
	\]
	against $w$ and $U_{\mathrm{ext}}$ separately
	now gives
	\begin{equation}
	\label{eq:ULU-identity}
	\mathcal Q(w)-\frac2n S(w)
	=-\int_\Omega U\mathcal L_\Delta U_{\mathrm{ext}}\,dx
	=\mathcal Q(U_{\mathrm{ext}})-\frac2n S(U_{\mathrm{ext}}).
	\end{equation}	
	Since $A(U_{\mathrm{ext}})=A_*m_{x_0,\varepsilon}$, we have
	\begin{equation*}
		%\label{eq:truncation-deficit-identity}
		\mathcal G(v_{x_0,\varepsilon})
		=\frac{\mathcal G(U_{\mathrm{ext}})+m_{x_0,\varepsilon}\log(1/m_{x_0,\varepsilon})}{1-m_{x_0,\varepsilon}}+\log(1-m_{x_0,\varepsilon}).
	\end{equation*}
Then \eqref{eq:G-zxe} follows from
	\eqref{eq:exterior-bubble-estimates}.

Notice that
	\[
	\frac1{A_*}\int_{\mathbb R^n}U^2\log(\varepsilon^nU^2)\,dx=\sigma_*,
	\qquad
	\int_{\mathbb R^n}U^2\bigl|\log(\varepsilon^nU^2)\bigr|^2\,dx\le C.
	\]
	By the Cauchy--Schwarz's inequality,
	\[
	\left|\int_{\Omega^c}U^2\log(\varepsilon^nU^2)\,dx\right|
	\le C\sqrt{m_{x_0,\varepsilon}}.
	\]
Then
	\[
	\frac{S(v_{x_0,\varepsilon})}{A_*}
	=\log\frac1{\varepsilon^n}
	+\frac{\displaystyle\sigma_*
		-\frac1{A_*}\int_{\Omega^c}U^2\log(\varepsilon^nU^2)\,dx}{1-m_{x_0,\varepsilon}}
	-\log(1-m_{x_0,\varepsilon}).
	\]
	This proves \eqref{eq:S-zxe}.

	For nonnegative $v\in\mathscr A_*$, one has
	\[
	A(v+U_{\mathrm{ext}})=A_*(1+m_{x_0,\varepsilon}),\qquad
	S(v+U_{\mathrm{ext}})=S(v)+S(U_{\mathrm{ext}}).
	\]
	Writing $v=U+(v-U)$ and using \eqref{eq:ULU-identity}, we obtain
	\begin{equation*}
		%\label{eq:exterior-completion-identity}
		\begin{aligned}
			\mathcal G(v)-\mathcal G(v+U_{\mathrm{ext}})
			&=\mathcal G(U_{\mathrm{ext}})+m_{x_0,\varepsilon}\log\frac{1}{m_{x_0,\varepsilon}}-(1+m_{x_0,\varepsilon})\log(1+m_{x_0,\varepsilon})\\
			&\quad-\frac n{A_*}\int_\Omega(v-U)\mathcal L_\Delta U_{\mathrm{ext}}\,dx.
		\end{aligned}
	\end{equation*}
	By Lemma~\ref{lem:exterior-bubble-estimates}, $\mathcal G(v+U_{\mathrm{ext}})$ and $\mathcal G(U_{\mathrm{ext}})$ are nonnegative.
	Using the Cauchy--Schwarz's inequality, \eqref{eq:exterior-bubble-estimates} and
	$(1+m_{x_0,\varepsilon})\log(1+m_{x_0,\varepsilon})\le 2m_{x_0,\varepsilon}$ gives \eqref{eq:exterior-completion-lower}.
\end{proof}

By \eqref{eq:boundary-separation} and \eqref{eq:approximating-vs-peak-parameters},
$|\overline x_q-x_q|=o(\mu_q)=o(d(x_q))$.
Thus $\overline x_q\in\Omega$ for $q$ close to $1$ and
\begin{equation*}
	%\label{eq:approximating-boundary-scale-separation}
	d(\overline x_q)\sim d(x_q),
	\qquad
	\frac{\overline\varepsilon_q}{d(\overline x_q)}\longrightarrow0.
\end{equation*}
Let $m_q:=m_{\overline x_q,\overline\varepsilon_q}$. By \eqref{eq:mxe-expansion},
\begin{equation}
	\label{eq:mbar-moving-expansion}
	m_q=b(\overline x_q)\overline\varepsilon_q^n(1+o(1))\longrightarrow0.
\end{equation}
Then \eqref{eq:entropy-sharp-lower-epsilon} becomes
\begin{equation}
	\label{eq:entropy-final-lower}
	\frac{S(v_q)}{A_*}
	=\log\frac{b(\overline x_q)}{m_q}+\sigma_*+o(1).
\end{equation}

\begin{proposition}
	\label{prop:relative-comparison}
	As $q\to1^-$,
	\begin{equation}
		\label{eq:theta-b-convergence}
		\mathcal G(v_q)\sim m_q\log\frac1{m_q}\sim\delta,
		\qquad b(\overline x_q)\rightarrow b_*.
	\end{equation}
\end{proposition}

\begin{proof}
	Applying \eqref{eq:exterior-completion-lower} with $v=v_q$ and
	$U=\overline U_q$ and using \eqref{eq:L2-first-bubble}, we obtain
	\[
	m_q\log\frac1{m_q}
	\le\mathcal G(v_q)+C\sqrt{m_q\mathcal G(v_q)}+Cm_q
	\le\left(\sqrt{\mathcal G(v_q)}+C'\sqrt{m_q}\right)^2.
	\]
	Then
	\begin{equation}
		\label{eq:relative-deficit-lower}
		\mathcal G(v_q)\ge(1-o(1))m_q\log\frac1{m_q}.
	\end{equation}

	Fix $t>0$ and $x_0\in\mathcal A_\Omega$, and set
	\[
	\varepsilon^n:=\frac{tm_q}{b_*}.
	\]
	Then $\varepsilon\to0$, so $\varepsilon\le d(x_0)/2$ for $q$ close to $1$.
	By \eqref{eq:mxe-expansion}, $m_{x_0,\varepsilon}=tm_q(1+o(1))$.
	Since $\log(1/m_{x_0,\varepsilon})\sim\log(1/m_q)$,
	\eqref{eq:G-zxe}, \eqref{eq:S-zxe} and \eqref{eq:entropy-final-lower} give
	\[
	\begin{aligned}
		\mathcal G(v_{x_0,\varepsilon})
		&=(t+o(1))m_q\log\frac1{m_q},\\
		\frac{S(v_{x_0,\varepsilon})-S(v_q)}{A_*}
		&=-\log t-\log\frac{b(\overline x_q)}{b_*}+o(1).
	\end{aligned}
	\]
Then
	\[
	\mathcal G(v_q)\le\mathcal G(v_{x_0,\varepsilon})
	+\delta\,\frac{S(v_{x_0,\varepsilon})-S(v_q)}{A_*}.
	\]
	Set $\theta_q:=m_q\log(1/m_q)/\delta$. Dividing by $\delta$
	and using \eqref{eq:relative-deficit-lower}, we obtain
	\begin{equation}
		\label{eq:relative-mass-comparison}
		(1-o(1))\theta_q
		\le\frac{\mathcal G(v_q)}{\delta}
		\le(t+o(1))\theta_q-\log t-\log\frac{b(\overline x_q)}{b_*}+o(1).
	\end{equation}
	Taking $t=1/2$ and using $b(\overline x_q)\ge b_*$ gives
	$(1/2+o(1))\theta_q\le\log2+o(1)$. Thus $\theta_q$ is bounded.
	Taking $t=1$ now yields
	\[
	b(\overline x_q)\rightarrow b_*,
	\qquad \frac{\mathcal G(v_q)}{\delta}=\theta_q+o(1).
	\]
	Along any subsequence with $\theta_q\to\theta$,
	\eqref{eq:relative-mass-comparison} gives
	\[
	(t-1)\theta-\log t\ge0\qquad\text{for every }t>0.
	\]
	The left-hand side attains its minimum at $t=1$, so  $\theta=1$, and $\theta_q\to1$. Then \eqref{eq:theta-b-convergence} follows.
\end{proof}

\begin{proof}[Proof of Theorem~\ref{thm:main-introduction} (II)]
	By \eqref{eq:theta-b-convergence}, $I_\Omega(\overline x_q)\to I_*$.
	Lemma~\ref{lem:I-Omega-boundary-growth} and
	$|\overline x_q-x_q|=o(\mu_q)$ give $d_0>0$ such that
	\begin{equation}
		\label{eq:xbar-fixed-interior}
		d(\overline x_q)\ge2d_0,\qquad d(x_q)\ge d_0
	\end{equation}
	for $q$ close to $1$. Thus $x_q$ and $\overline x_q$ have the same
	limit in $\Omega$, which belongs
	to $\mathcal A_\Omega$ by the continuity of $I_\Omega$. It follows that
	\begin{equation*}
		%\label{eq:xq-selection}
		\operatorname{dist}(x_q,\mathcal A_\Omega)\rightarrow0.
	\end{equation*}

	By $m_q\log(1/m_q)\sim\delta$ we have
	\[
	-\log(\delta)=\log\frac1{m_q}-\log\log\frac1{m_q}+o(1)
	\sim\log\frac1{m_q}.
	\]
	Hence, by \eqref{eq:mbar-moving-expansion} and \eqref{eq:theta-b-convergence},
	\begin{equation}
		\label{eq:mbar-asymptotic}
		m_q\sim -\frac{\delta}{\log(\delta)},
		\qquad
		\overline\varepsilon_q^n\sim -\frac{\delta}{b_*\log(\delta)}.
	\end{equation}
	Since $\overline\varepsilon_q^n\sim\beta_n^2\mu_q^n$
	by \eqref{eq:approximating-vs-peak-parameters}, we obtain
	\begin{equation*}
		%\label{eq:mu-exact-scale}
		\mu_q^n\sim\frac{A_*}{\beta_n^4I_*}
		\frac{1-q}{|\log(1-q)|}.
	\end{equation*}
	Finally, $M_q\mu_q^{n/2}=M_q^\delta\to1$ by
	\eqref{eq:peak-height-power-limit}. Hence
	\begin{equation}
		\label{eq:Mq-exact-height}
		M_q\sim\left(
		\frac{\beta_n^4I_*}{A_*}
		\frac{|\log(1-q)|}{1-q}
		\right)^{1/2}.
		\qedhere
	\end{equation}
\end{proof}

We also have the following corollary.
\begin{corollary}
	\label{cor:quantitative-bubble-energy}
	As $q\to1^-$,
	\begin{equation}
		\label{eq:matched-deficit-and-remainder}
		\|v_q-\overline U_q\|_2^2=O(\delta)
	\end{equation}
	and
	\begin{equation}
		\label{eq:matched-energy-expansion}
		\mathcal F_\delta(v_q)
		=q\log\frac{c_q}{qc_1}
		=\delta\left[
		-\log(\delta)+\log(-\log(\delta))+\log b_*+\sigma_*+1+o(1)
		\right].
	\end{equation}
\end{corollary}

\begin{proof}
	The first estimate follows from \eqref{eq:L2-first-bubble}
	and $\mathcal G(v_q)\sim\delta$. By \eqref{eq:entropy-final-lower},
	\eqref{eq:theta-b-convergence} and \eqref{eq:mbar-asymptotic},
	\[
	\frac{S(v_q)}{A_*}
	=-\log(\delta)+\log(-\log(\delta))+\log b_*+\sigma_*+o(1).
	\]
	By using $\mathcal F_\delta(v_q)=\mathcal G(v_q)+\delta S(v_q)/A_*$
	and  \eqref{eq:exact-scalar-reduction}, we have \eqref{eq:matched-energy-expansion}.
\end{proof}

\section{Proof of Theorem~\ref{thm:main-introduction} (III)}
\label{sec:mass-outer-profile}

Throughout this section, we work along a sequence $q_j\to1^-$,
denoted simply by $q$, such that
$x_q\to x_*\in\mathcal A_\Omega.$ 
Here $\delta_{x_*}$ denotes the Dirac measure at $x_*$.
\begin{lemma}
	\label{cor:mass-concentration}
	As $q\to1^-$ such that $x_q\to x_*\in\mathcal A_\Omega$,
	\[
	u_q^2\,dx\rightharpoonup A_*\delta_{x_*}
	\qquad\text{as finite measures on }\overline\Omega.
	\]
\end{lemma}

\begin{proof}
	Since $s_q\to1$ and $\|v_q-\overline U_q\|_2\to0$,
	\[
	\|u_q^2-\overline U_q^2\|_1
	\le(\|u_q\|_2+\|\overline U_q\|_2)\|u_q-\overline U_q\|_2\to0.
	\]
	By \eqref{eq:approximating-vs-peak-parameters},
	$\overline x_q\to x_*$ and $\overline\varepsilon_q\to0$.
	A change of variables gives
	$\overline U_q^2\,dx\rightharpoonup A_*\delta_{x_*}$ on $\mathbb R^n$.
	The assertion follows.
\end{proof}

Set
\[
Z_q:=M_qu_q,\qquad
\kappa_n:=\frac{2|\mathbb S^{n-1}|}{n}\,\beta_n^2.
\]
By \eqref{eq:Mq-exact-height},
\begin{equation}
	\label{eq:Lq-vs-Ldelta}
	\log M_q\sim -\frac12\log(\delta).
\end{equation}

\begin{lemma}
	As $q\to1^-$ such that $x_q\to x_*\in\mathcal A_\Omega$,
	\begin{equation}
		\label{eq:log-source-concentration}
		\frac{Z_q}{\log M_q}\,dx\rightharpoonup\kappa_n\delta_{x_*}
		\qquad\text{as finite measures on }\overline\Omega.
	\end{equation}
\end{lemma}

\begin{proof}
	By \eqref{eq:matched-deficit-and-remainder},
	\eqref{eq:Mq-exact-height}, and \eqref{eq:Lq-vs-Ldelta},
	\[
	\frac{M_q}{\log M_q}\|v_q-\overline U_q\|_{L^1(\Omega)}
	\le |\Omega|^{1/2}\frac{M_q}{\log M_q}\|v_q-\overline U_q\|_2
	=O((-\log(\delta))^{-1/2})\to0.
	\]
	Since $v_q=s_qu_q$ and $s_q\to1$, it remains to compute the limit
	for $\overline U_q=U_{\overline x_q,\overline\varepsilon_q}$.
	
	By \eqref{eq:xbar-fixed-interior}, there are fixed $0<r<R$ such that
	\[
	B_r(\overline x_q)\subset\Omega\subset B_R(\overline x_q)
	\qquad\text{for $q$ close to $1$}.
	\]
Then
	\[
	\int_\Omega\overline U_q\,dx
	=\beta_n\overline\varepsilon_q^{n/2}
	\left(|\mathbb S^{n-1}|\log\frac1{\overline\varepsilon_q}+O(1)\right).
	\]
	By \eqref{eq:approximating-vs-peak-parameters} and $M_q^\delta\to1$,
	\[
	M_q\overline\varepsilon_q^{n/2}\to\beta_n,
	\qquad
	\frac{\log(1/\overline\varepsilon_q)}{\log M_q}\to\frac2n.
	\]
	It follows that
	\[
	\frac{M_q}{\log M_q}\int_\Omega\overline U_q\,dx\to\kappa_n.
	\]
	
	Since $\overline x_q\to x_*$, for each fixed $\rho>0$ we have
	\[
	\frac{M_q}{\log M_q}
	\int_{\Omega\setminus B_\rho(x_*)}\overline U_q\,dx
	\le C_\rho\frac{M_q\overline\varepsilon_q^{n/2}}{\log M_q}
	\to0.
	\]
	Thus $(M_q/\log M_q)\overline U_q\mathbf1_\Omega\,dx
	\rightharpoonup\kappa_n\delta_{x_*}$ as finite measures on $\overline\Omega$.
	Then by $s_q\to1$ we have \eqref{eq:log-source-concentration}.
\end{proof}

\begin{proof}[Proof of Theorem~\ref{thm:main-introduction} (III)]
	Lemma~\ref{cor:mass-concentration} gives the limit of $u_q^2\,dx$.
	Now we prove
	\begin{equation}
		\label{eq:outer-profile-convergence}
		Z_q(x)\to Z_*(x):=\frac{\beta_n^2}{|x-x_*|^n}
		\qquad\text{locally uniformly in }\Omega\setminus\{x_*\}.
	\end{equation}
	
	Fix a compact set $K\subset\Omega\setminus\{x_*\}$ and choose open sets
	$U_1,U_2$ with
	\[
	K\subset U_1\subset U_2\subset\Omega\setminus\{x_*\}.
	\]
	By \eqref{eq:uq-global-bound} and $M_q^\delta\to1$,
	$Z_q$ and $Z_q\log Z_q$ are uniformly bounded on $\overline U_2$. Choose $0<r<\min\{1,\operatorname{dist}(\overline U_1,U_2^c)\}$.
	For $x\in U_1$ and $f$ locally Dini continuous in $U_2$, set
	\[
	\mathcal P_rf(x):=c_n\int_{B_r}\frac{f(x)-f(x+z)}{|z|^n}\,dz,
	\qquad
	j_r(z):=\mathbf1_{\{|z|\ge r\}}|z|^{-n}.
	\]
	With $\Lambda_q:=(4q/n)\log M_q+\rho_n+2\log(1/r)$,
	the equation for $Z_q$ reads
	\[
	\mathcal P_rZ_q+\Lambda_qZ_q
	=\frac{4q}{n}Z_q\log Z_q+c_nj_r*Z_q
	\qquad\text{in }U_1.
	\]
	
	For $0<s<\operatorname{dist}(x_*,\overline U_1)-r$, 
	\[
	\begin{aligned}
		|j_r(x-y)-|x-x_*|^{-n}|&\le C_rs,
		&&x\in\overline U_1,\quad y\in B_s(x_*),\\
		|j_r(x-y)-|x-x_*|^{-n}|&\le C_r,
		&&x\in\overline U_1,\quad y\in\Omega.
	\end{aligned}
	\]
	By \eqref{eq:log-source-concentration},
	\[
	\limsup_{q\to1^-}\sup_{x\in\overline U_1}
	\left|\frac{(j_r*Z_q)(x)}{\log M_q}
	-\frac{\kappa_n}{|x-x_*|^n}\right|\le C_rs.
	\]
	Letting $s\to0$ gives
	\begin{equation}
		\label{eq:far-field-source-limit}
		\frac{c_n}{\log M_q}(j_r*Z_q)(x)
		\to\frac{c_n\kappa_n}{|x-x_*|^n}
		=\frac4nZ_*(x)
		\qquad\text{uniformly on }\overline U_1.
	\end{equation}
	
	Set $w_q:=Z_q-Z_*$ on $\overline U_2$. Then
	\begin{equation}
		\label{eq:outer-error-equation}
		\mathcal P_rw_q+\Lambda_qw_q=R_q
		\qquad\text{in }U_1,
	\end{equation}
	where
	\[
	R_q:=\frac{4q}{n}Z_q\log Z_q+c_nj_r*Z_q
	-\Lambda_qZ_*-\mathcal P_rZ_*.
	\]
	By \eqref{eq:far-field-source-limit},
	\begin{equation*}
		%\label{eq:outer-residual-small}
		\|R_q\|_{L^\infty(U_1)}=o(\log M_q),
		\qquad \Lambda_q\sim\frac4n\log M_q.
	\end{equation*}
	
	Choose $C_0>0$ such that $|w_q|\le C_0$ on $\overline U_2$ for $q$ close to $1$.
	Take a smooth $\chi\ge0$ which vanishes near $K$ and satisfies
	$\chi\ge3C_0$ on $\overline U_2\setminus U_1$.
	If $\sup_K w_q>0$, then $w_q-\chi$ attains its maximum on
	$\overline U_2$ at a point $y_q\in U_1$. Hence
	\[
	w_q(y_q)\ge\sup_K w_q,
	\qquad
	\mathcal P_rw_q(y_q)\ge\mathcal P_r\chi(y_q)\ge-C_\chi,
	\]
	where $C_\chi$ is independent of $q$ for fixed $r$ and $\chi$.
	Apply \eqref{eq:outer-error-equation} at $y_q$ and repeat the argument
	for $-w_q$. We obtain
	\[
	\sup_{x\in K}|w_q(x)|
	\le\frac{\|R_q\|_{L^\infty(U_1)}+C_\chi}{\Lambda_q}
	\to0.
	\]
	This proves \eqref{eq:outer-profile-convergence}.	
%	If $\mathcal A_\Omega=\{x_*\}$, then \eqref{eq:xq-selection}	gives $x_q\to x_*$ for the full family. Both measure limits and	\eqref{eq:outer-profile-convergence} then hold without passing to a subsequence.
\end{proof}

\vskip 1cm
\noindent {\bf Acknowledgements}\par\vspace{\baselineskip}

The project is supported by  the
National Natural Science Foundation of China (Grant No. 12371119).

\vskip 1cm
\noindent {\bf Generative AI disclosure}\par\vspace{\baselineskip}

The authors initiated this research and led it throughout its
development. Generative artificial intelligence assisted with the development and review of mathematical arguments, literature searches and reference checks, language editing, and \LaTeX{} typesetting. The authors take full responsibility for the manuscript’s accuracy and integrity,
including its mathematical statements and proofs.

\end{document}